\documentclass[10pt,a4paper]{amsart}
\usepackage[utf8]{inputenc}
\usepackage[T1]{fontenc}
\usepackage[english]{babel}
\usepackage{amsmath,amssymb,amsthm}
\usepackage{mathtools}
\usepackage[hidelinks]{hyperref}
\usepackage{geometry}
\usepackage{xcolor}
\usepackage{tikz}

\usepackage{booktabs}
\usepackage{multirow}

\allowdisplaybreaks[2]
\usepackage{mathtools}
\mathtoolsset{showonlyrefs}

\newtheorem{theorem}{Theorem}[section]
\newtheorem{proposition}[theorem]{Proposition}
\newtheorem{lemma}[theorem]{Lemma}
\newtheorem{corollary}[theorem]{Corollary}
\newtheorem{remark}[theorem]{Remark}

\newenvironment{resultitems}
  {\begin{enumerate}
   
   }
  {\end{enumerate}}

\RequirePackage{dsfont}

\newcommand{\R}{\field{R}}

\newcommand{\field}[1]{\mathbb{#1}}
\newcommand{\wto}{\rightharpoonup}

\def\sideremark#1{\ifvmode\leavevmode\fi\vadjust{\vbox to0pt{\vss
 \hbox to 0pt{\hskip\hsize\hskip1em
 \vbox{\hsize3cm\tiny\raggedright\pretolerance10000
  \noindent #1\hfill}\hss}\vbox to8pt{\vfil}\vss}}}%

\numberwithin{equation}{section}

\title[Ground state and least energy solutions]{Ground state and least energy solutions for cooperative systems
with Neumann boundary conditions}
\author {Rafael L\'opez-Soriano$^\#$, Simone Mauro$^{*}$}

 \address{$\#$ Universidad de Granada \\
	IMAG, Departamento de An\'alisis Matem\'atico \\
		Campus Fuentenueva 	\\	18071 Granada, Spain. }
 \email{ralopezs@ugr.es}

\address{* Dipartimento di Matematica e Informatica, UNICAL,
Ponte Pietro  Bucci 31B, 87036 Arcavacata di Rende, Cosenza, Italy.}

 \email{simone.mauro@unical.it}


	\thanks{Rafael López-Soriano has been supported by the  MICIN/AEI through
		the Grant PID2024-155314NB-I00 and by J. Andalucia via the Research Group FQM-116.}

\date{}

\begin{document}

\begin{abstract}
We study ground state and least energy solutions for a class of cooperative nonlinear Schr\"odinger systems with Neumann boundary conditions. The model allows for both subcritical and critical nonlinearities. Without excluding constant or semi-trivial states, we establish the existence of ground states for every positive coupling parameter and characterize their semi-trivial or fully nontrivial nature. Strong cooperation yields fully nontrivial ground states, whereas the weak-coupling behavior depends on the interaction exponents and on the scalar ground-state energy levels. Moreover, we prove the existence of positive fully nontrivial least energy solutions for sufficiently small coupling throughout the admissible subcritical and critical ranges, even when ground states are semi-trivial. In an asymmetric weak-coupling regime, the ground-state energy equals the lower scalar energy, whereas the least energy among fully nontrivial solutions converges to the higher one. In this case, the corresponding positive minimizers converge strongly to a semi-trivial state of higher energy. We also derive sufficient
conditions for nonconstancy, including a spectral criterion
uniform in the coupling parameter. Our approach combines minimization on one- and two-constraint Nehari sets with compactness arguments adapted to critical Neumann problems.
\end{abstract}
\maketitle

\section{Introduction}
In this paper we consider nonlinear Schr\"odinger systems with Neumann boundary conditions in a bounded domain. More precisely, let $\Omega\subset\mathbb R^N$ be a bounded $C^2$ domain, $N\ge1$, and consider
\begin{equation}\tag{$\mathcal P_\nu$}\label{eq:general-neumann-system}
\begin{cases}
-\Delta u+\lambda_1u
=
|u|^{q-2}u+\nu\alpha|u|^{\alpha-2}u|v|^\beta
&\text{in }\Omega,\\[2mm]
-\Delta v+\lambda_2v
=
|v|^{q-2}v+\nu\beta|u|^\alpha|v|^{\beta-2}v
&\text{in }\Omega,\\[2mm]
\partial_\eta u=\partial_\eta v=0
&\text{on }\partial\Omega,
\end{cases}
\end{equation}
where $\eta$ denotes the outward unit normal,
\begin{equation}\label{eq:hypar}
\lambda_1,\lambda_2,\nu>0,\qquad \alpha,\beta>1,
\end{equation}
and the exponents satisfy the natural subcritical or critical conditions
\begin{equation}\label{hp exponents}
2<q\le2^*,\qquad
\alpha+\beta\le2^*,\qquad
2^*:=\frac{2N}{N-2}\quad\text{if }N\ge3,
\end{equation}
with the convention $2^*=+\infty$ if $N=1,2$. The parameter $\nu$ measures the strength of the cooperative interaction. The pure and mixed nonlinearities are allowed to have different homogeneities, so that $q$ and $\alpha+\beta$ need not coincide and either may reach the critical Sobolev exponent.

Systems of the form \eqref{eq:general-neumann-system} are connected with the standing-wave problem for coupled nonlinear Schr\"odinger equations. To see this, consider the time-dependent system
\begin{equation}\label{eq:time-dependent-NLS}
\begin{cases}
-i\partial_t\Psi_1-\Delta\Psi_1
=|\Psi_1|^{q-2}\Psi_1+\nu\alpha|\Psi_1|^{\alpha-2}\Psi_1|\Psi_2|^\beta,\\[1mm]
-i\partial_t\Psi_2-\Delta\Psi_2
=|\Psi_2|^{q-2}\Psi_2+\nu\beta|\Psi_1|^\alpha|\Psi_2|^{\beta-2}\Psi_2,
\end{cases}
\quad\text{in }\Omega\times\mathbb R,
\end{equation}
endowed with homogeneous Neumann boundary conditions. Substituting the standing-wave ansatz
\[
\Psi_1(x,t)=e^{i\lambda_1t}u(x),\qquad
\Psi_2(x,t)=e^{i\lambda_2t}v(x),
\]
{with real-valued profiles $u,v$} into \eqref{eq:time-dependent-NLS} yields \eqref{eq:general-neumann-system}. The physical motivation comes from the cubic case. Coupled cubic nonlinear Schr\"odinger equations arise as mean-field models for multicomponent Bose--Einstein condensates and in nonlinear optics; see, for instance, \cite{Esry1997,Frantzeskakis2010,Kivshar1998}. After normalization of the self-interaction coefficients, the two-component Gross--Pitaevskii system corresponds in our notation to
$q=4,\alpha=\beta=2$, with cross-interaction coefficient $2\nu$. The general exponents considered in \eqref{eq:general-neumann-system} should be viewed as a mathematical extension of this model, encompassing nonlinear Schr\"odinger systems with different homogeneities. The Neumann condition corresponds to vanishing normal flux and may therefore be interpreted as a reflecting or impermeable boundary.

Unlike the Dirichlet case, Neumann boundary conditions allow
nonzero constant solutions, which may compete energetically
with nonconstant states. Indeed, for every $\lambda>0$,
the scalar problem
\begin{equation}\tag{$\mathcal Q_\lambda$}\label{eq:scalar-intro}
\begin{cases}
-\Delta w+\lambda w=|w|^{q-2}w
&\text{in }\Omega,\\
\partial_\eta w=0
&\text{on }\partial\Omega
\end{cases}
\end{equation}
admits the constant solutions
$w\equiv\pm\lambda^{1/(q-2)}$.

Moreover, since $\alpha,\beta>1$, any nontrivial solution
$w_{\lambda_i}$ of \eqref{eq:scalar-intro} with
$\lambda=\lambda_i$ gives rise to a semi-trivial solution
$(w_{\lambda_1},0)$ or $(0,w_{\lambda_2})$ of
\eqref{eq:general-neumann-system}, independently of $\nu$.
Consequently, ground states of the coupled system need not
be fully nontrivial, and determining which configurations
minimize the energy becomes a central question of our analysis.

The scalar Neumann problem also differs substantially from its Dirichlet counterpart in the critical regime. Concentration may occur at the boundary, and the relevant compactness threshold is governed by the sharp half-space Sobolev constant. We refer to
\cite{adimurthimancini1,comte1991existence,lin1988large,saldana2022least}
and the references therein for the scalar theory. For the slightly supercritical pure Neumann problem, see also \cite{pistoia2023existence}.

The variational analysis of coupled nonlinear Schr\"odinger systems has a long history. In the whole space, works such as
\cite{LinWei05,MMP06,AC07,Sirakov07} established existence and nonexistence results for positive, bound and ground states, with particular attention to the dependence on the coupling parameters and to the competition between semi-trivial and fully nontrivial configurations. For cooperative systems with more general homogeneous nonlinearities, Mandel \cite{Mandel15} obtained existence and nonexistence results for minimal energy solutions through minimization under separate Nehari constraints. For indefinite cooperative Dirichlet systems, see also \cite{clapp2022solutions}; for regularity in strongly competitive Schr\"odinger systems, see \cite{NTTV10}. For quasilinear systems with homogeneous Dirichlet boundary conditions, in \cite{CaninoMauro2025}, Canino and Mauro obtain the existence of least energy solutions in both the cooperative and competitive regimes by means of nonsmooth critical point theory.

The presence of critical nonlinearities substantially changes the variational picture because of the loss of compactness. For critical Schr\"odinger systems on bounded domains with Dirichlet boundary conditions, Chen and Zou \cite{CZ12,CZ15} investigated the existence of positive least energy solutions and their dependence on the coupling parameter. An early systematic study of doubly critical coupled systems in $\mathbb R^N$ is due to Abdellaoui, Felli and Peral \cite{AFP}. They considered equations involving Hardy potentials, critical Sobolev nonlinearities and a mixed interaction with general exponents $\alpha,\beta>1$. Their analysis combines a detailed description of Palais--Smale sequences with minimization and mountain-pass arguments, yielding ground states, higher-energy critical points and branches of positive solutions bifurcating from the uncoupled problem. Particularly relevant for the present paper is their analysis of the semi-trivial states: the variational geometry changes according to the position of the interaction exponents relative to two, leading to different weak- and strong-coupling regimes.

The fully critical case was studied further by Chen and Zou \cite{ChenZou15} for a system with Hardy potentials and $
\alpha+\beta=2^*$ in $\mathbb R^N$. They obtained positive ground states for several ranges of the parameters and established symmetry properties of such solutions. Their results also show a marked dependence of the least energy level on whether the interaction exponents lie below or above two, and include perturbative existence results in the small-coupling regime despite the severe lack of compactness of the critical problem.

This line of research was subsequently extended to more general critical interactions. Colorado, L\'opez-Soriano and Ortega \cite{CLSO} considered systems with Hardy potentials, critical pure nonlinearities and mixed terms up to critical growth. They obtained ground states for sufficiently large positive coupling and, under suitable assumptions, also for weak coupling, together with bound states characterized by a mountain-pass construction on the Nehari manifold. In \cite{ALSO}, the authors introduced Hardy--Sobolev critical nonlinearities, allowing singular critical pure and mixed terms of different orders and describing the existence of ground and bound states in terms of the coupling parameter, the Hardy parameters and the interaction exponents. Complementing these variational existence results, Esposito, L\'opez-Soriano and Sciunzi \cite{ELS} studied qualitative properties of positive solutions for doubly critical systems, proving symmetry and monotonicity results and obtaining classification theorems in terms of synchronized profiles in suitable parameter regimes.

The closest antecedent is the work of Mauro, Schiera and Tavares \cite{MST}, who study the cubic system on bounded domains with homogeneous Neumann boundary conditions. They treat both cooperative and competitive interactions, including the critical dimension $N=4$, and investigate the existence of nonconstant least energy solutions. Depending on the parameters, their arguments rely on linking methods, minimization on suitable Nehari sets, or direct minimization among nontrivial solutions. Their work also emphasizes a feature specific to the Neumann setting: constant solutions are naturally present and may compete energetically with semi-trivial and fully nontrivial states.

The system considered here combines several aspects of these different theories which, to the best of our knowledge, have not been treated simultaneously. We work on a bounded domain with Neumann boundary conditions, allow the pure and mixed nonlinearities to have different homogeneities, permit either of them to reach the critical Sobolev exponent, and impose only $\alpha,\beta>1$. This is not merely a technical extension of the cubic case, since the
structure of the problem depends on the position of $\alpha$ and $\beta$ relative to two. Moreover, constant states are included in the variational problem rather than excluded a priori. Thus the analysis must account simultaneously for the boundary concentration phenomena characteristic of critical Neumann problems, the competition with constant and semi-trivial solutions, and the change in the local variational geometry when one of the interaction exponents crosses the value two.

Our aim is to provide a unified variational treatment of
\eqref{eq:general-neumann-system} throughout the subcritical and critical
ranges. We address three related questions: whether ground states are
semi-trivial or fully nontrivial; whether a fully nontrivial least energy
solution exists even when the ground states are semi-trivial; and how the
corresponding energy levels and solutions behave as the coupling becomes
weak or strong.

Let us point out that the energy functional associated with
\eqref{eq:general-neumann-system} is
\begin{equation}\label{eq:intro-energy}
J_\nu(u,v)
=
\frac12\|u\|_{\lambda_1}^2
+\frac12\|v\|_{\lambda_2}^2
-\frac1q\int_\Omega(|u|^q+|v|^q)
-\nu\int_\Omega |u|^\alpha|v|^\beta,
\end{equation}
defined on
\[
H:=H^1(\Omega)\times H^1(\Omega),
\qquad
\|w\|_\lambda^2
:=
\int_\Omega\bigl(|\nabla w|^2+\lambda w^2\bigr).
\]
We distinguish the \emph{ground-state level}
\begin{equation}\label{gb}
g_\nu
:=
\inf\left\{
J_\nu(u,v):
(u,v)\in H\setminus\{(0,0)\},
J_\nu'(u,v)=0
\right\}
\end{equation}
from the \emph{least energy level among fully nontrivial solutions}
\begin{equation}\label{db}
\ell_\nu
:=
\inf\left\{
J_\nu(u,v):
J_\nu'(u,v)=0,
u\not\equiv0,
v\not\equiv0
\right\}.
\end{equation}
Thus $g_\nu\le\ell_\nu$, and the inequality may be strict.

At $\nu=0$ the functional decouples as
\[
J_0(u,v)
=
\mathcal I_{\lambda_1}(u)
+
\mathcal I_{\lambda_2}(v),
\]
where
\[
\mathcal I_\lambda(w)
:=
\frac12\|w\|_\lambda^2
-\frac1q\int_\Omega |w|^q
\]
is the energy functional associated with the scalar problem
\eqref{eq:scalar-intro}. We denote its least energy level by
\[
L_\lambda
:=
\inf\left\{
\mathcal I_\lambda(w):
w\in H^1(\Omega)\setminus\{0\},
\mathcal I_\lambda'(w)=0
\right\},
\]
and set
\[
L:=\min\{L_{\lambda_1},L_{\lambda_2}\}.
\]
Since every scalar solution gives rise to a semi-trivial solution of the
coupled system, we have
\[
g_\nu\le L
\qquad\text{for every }\nu>0.
\]
Moreover, $\lambda\mapsto L_\lambda$ is strictly increasing, and hence
\[
\lambda_1<\lambda_2
\quad\Longrightarrow\quad
L_{\lambda_1}<L_{\lambda_2}.
\]

Our first step is to show that the ground-state level is attained for every
$\nu>0$, also when one or both nonlinearities have critical growth. 
The main issue is compactness: when a critical exponent is present, we show
that the corresponding minimization level lies strictly below the boundary
concentration threshold.

\begingroup
\begin{theorem}\label{thm:ground-state-attained}
Under assumptions \eqref{eq:hypar}--\eqref{hp exponents},
for every $\nu>0$ the ground-state level $g_\nu$ is attained.
A ground state can be chosen nonnegative, with each nonzero component
strictly positive in $\Omega$.
\end{theorem}
\endgroup

The next question is whether the ground state is semi-trivial or fully nontrivial. For weak coupling, the answer depends both on the ordering of the scalar levels and on the exponent of the component which vanishes along the lower-energy semi-trivial state.

\begin{theorem}\label{thm:intro-ground-classification}
Set $L=\min\{L_{\lambda_1},L_{\lambda_2}\}$. Then the following alternatives hold.
\begin{resultitems}
\item\label{case:gs-semitrivial} If
\[
\begin{gathered}
\lambda_1<\lambda_2\ \text{and}\ \beta\ge2,
\qquad\text{or}\qquad
\lambda_2<\lambda_1\ \text{and}\ \alpha\ge2,\\
\text{or}\qquad
\lambda_1=\lambda_2\ \text{and}\ \alpha,\beta\ge2,
\end{gathered}
\]
there exists $\nu_*>0$ such that
\[
g_\nu=L
\qquad\text{for }0<\nu<\nu_*,
\]
and every ground state is semi-trivial. In the first two cases, its nonzero component is a scalar least energy solution corresponding to the smaller parameter $\lambda_i$.

\item\label{case:gs-nontrivial} If
\[
\begin{gathered}
\lambda_1<\lambda_2\ \text{and}\ 1<\beta<2,
\qquad\text{or}\qquad
\lambda_2<\lambda_1\ \text{and}\ 1<\alpha<2,\\
\text{or}\qquad
\lambda_1=\lambda_2\ \text{and}\ \min\{\alpha,\beta\}<2,
\end{gathered}
\]
then
\[
g_\nu=\ell_\nu<L
\qquad\text{for every }\nu>0.
\]
In particular, every ground state is fully nontrivial.

\item\label{case:gs-large} For every fixed admissible choice of the remaining parameters, there exists $\nu^*>0$ such that
\[
g_\nu=\ell_\nu<L
\qquad\text{for every }\nu\ge\nu^*.
\]
Consequently, every ground state is fully nontrivial for sufficiently large coupling.
\end{resultitems}
\end{theorem}

The previous theorem reveals a transition between
semi-trivial and fully nontrivial ground states as the
coupling increases. Indeed, the ground-state level
$g_\nu$ is nonincreasing with respect to $\nu$ and
becomes strictly decreasing once it falls below $L$.
This motivates the definition
\[
\nu_\sharp:=
\sup\bigl(\{0\}\cup\{\nu>0:\ g_\nu=L\}\bigr).
\]
Under the assumptions of part (\ref{case:gs-semitrivial}), we have
$\nu_\sharp\ge\nu_*>0$, whereas part (\ref{case:gs-nontrivial}) yields
$\nu_\sharp=0$. Moreover, part (\ref{case:gs-large}) guarantees
$\nu_\sharp\le\nu^*<+\infty$.
For every $\nu>\nu_\sharp$, all ground states are
fully nontrivial and
\[
g_\nu=\ell_\nu<L.
\]
However, when $\nu_\sharp>0$, it remains open
whether the least energy level $\ell_\nu$ is attained
for all $\nu\in[\nu_0,\nu_\sharp]$, where $\nu_0$
is the small-coupling threshold in
Theorem~\ref{thm:intro-least-energy},
provided $\nu_0<\nu_\sharp$.

Finally, the ground-state energy satisfies
\begin{equation}\label{eq:intro-large-rate}
g_\nu\asymp\nu^{-\frac{2}{\alpha+\beta-2}}
\qquad\text{as }\nu\to+\infty.
\end{equation}

The threshold at the exponent two also has a local
variational interpretation. For general background on the Nehari manifold method, see \cite{szulkin2010method}. Consider the Nehari manifold
associated with $J_\nu$,
\[
\mathcal N_\nu:=
\left\{(u,v)\in H\setminus\{(0,0)\}:
\langle J_\nu'(u,v),(u,v)\rangle=0\right\}.
\]
Let $w_{\lambda_1}>0$ be a scalar least energy solution.
On $\mathcal N_\nu$, the semi-trivial state
$(w_{\lambda_1},0)$ is a local minimum when $\beta>2$, whereas it has a descending direction when $1<\beta<2$.

In the borderline case $\beta=2$, its nature is determined by a weighted Rayleigh quotient and by the size of $\nu$. The analogous statements hold for $(0,w_{\lambda_2})$, with $\alpha$ in place of $\beta$; see Theorem~\ref{thm:semi-trivial-nature}. Thus the value two marks a genuine change in the energy geometry near the coordinate axes, rather than merely a technical boundary between different estimates.

Neumann boundary conditions allow nonzero constant states,
so it is important to identify regimes in which no constant solution can
minimize the energy. There are two ways to exclude a given constant solution: one may
compare its energy with the lower scalar level, or perturb it along
a Neumann eigenfunction to obtain a direction of descent on
\(\mathcal N_\nu\).

\begin{proposition}\label{prop:nonconstant-general-condition}
Let $(u,v)$ be a ground state solution of
\eqref{eq:general-neumann-system} at level $g_\nu$.
Assume that, for every nonzero nonnegative constant solution
$(k_1,k_2)$ of \eqref{eq:general-neumann-system}, at least one
of the following conditions holds:
\begin{resultitems}
\item\label{alt:constant-energy}
\[
C\min\left\{
\lambda_1^{\frac{q}{q-2}-\frac N2},
\lambda_2^{\frac{q}{q-2}-\frac N2}
\right\}
<
|\Omega|
\min\left\{
\frac{q-2}{2q},
\frac{\alpha+\beta-2}{2(\alpha+\beta)}
\right\}
\left(\lambda_1 k_1^2+\lambda_2 k_2^2\right);
\]
\item\label{alt:constant-spectral}
\[
\mu_1(\Omega)(k_1^2+k_2^2)
<
(q-2)(k_1^q+k_2^q)
+\nu(\alpha+\beta)(\alpha+\beta-2)k_1^\alpha k_2^\beta.
\]
\end{resultitems}
Here $C>0$ {is the constant in Lemma~\ref{stima L_lambda}}, $\mu_1(\Omega)$ is the first positive Neumann eigenvalue
of $-\Delta$ in $\Omega$, and $(k_1,k_2)$ satisfies
\begin{equation}\label{eq:kk}
\begin{cases}
\lambda_1k_1^2=k_1^q+\nu\alpha k_1^\alpha k_2^\beta,\\[2mm]
\lambda_2k_2^2=k_2^q+\nu\beta k_1^\alpha k_2^\beta.
\end{cases}
\end{equation}
Then $(u,v)$ is nonconstant.
\end{proposition}
{
A direct consequence of condition~(\ref{alt:constant-spectral})
is a sufficient condition for nonconstancy depending only on the
linear parameters, the exponents and the domain. We thus obtain the following corollary.
}
\begin{corollary}\label{cor:intro-nonconstant}
Assume that
\[
\min\{\lambda_1,\lambda_2\}
>
\frac{\mu_1(\Omega)}{\min\{q-2,\alpha+\beta-2\}}.
\]
Then, for every $\nu>0$, every ground state of
\eqref{eq:general-neumann-system} is nonconstant.
\end{corollary}

\begin{remark}
{For a given constant solution,  conditions~(\ref{alt:constant-energy}) and
(\ref{alt:constant-spectral}) in
Proposition~\ref{prop:nonconstant-general-condition}
are independent, in the sense that neither implies the other}. To see this, consider the cubic case
$q=4$, $\alpha=\beta=2$ in dimension $N\leq 3$.

First, fix $0<\lambda_2<\mu_1(\Omega)/2$ and take
$0<\lambda_1<\lambda_2$. For the semi-trivial constant solution
$(0,\sqrt{\lambda_2})$, condition~(\ref{alt:constant-energy}) reads
\[
C\lambda_1^{2-N/2}<\frac{|\Omega|}{4}\lambda_2^2.
\]
Since \(2-N/2>0\), this inequality holds for all sufficiently small
$\lambda_1>0$. Condition~(\ref{alt:constant-spectral}) would require
$\mu_1(\Omega)<2\lambda_2$, which is excluded by the choice of
$\lambda_2$.

Conversely, fix $\lambda_1=\lambda_2=\lambda>\mu_1(\Omega)/2$.
For every $\nu>0$, the system admits the positive constant solution
$(a_\nu,a_\nu)$ with $a_\nu^2=\lambda/(1+2\nu)$.
For this solution, condition~(\ref{alt:constant-spectral}) reduces
to $\mu_1(\Omega)<2\lambda$ and hence holds for every $\nu>0$.
Condition~(\ref{alt:constant-energy}) becomes
\[
C\lambda^{2-N/2}
<
\frac{|\Omega|\lambda^2}{2(1+2\nu)}.
\]
The right-hand side tends to zero as $\nu\to+\infty$, so this
condition fails for sufficiently large $\nu$. Here the dependence
of condition~(\ref{alt:constant-energy}) on $\nu$ enters through
the amplitude $a_\nu$.
\end{remark}
\begin{remark}
{
The spectral alternative~(\ref{alt:constant-spectral}) also yields a sufficient condition in
terms of the volume of \(\Omega\). Writing
\(\omega_N=|B_1|\), where \(B_1\) is the unit ball in
\(\mathbb R^N\), recall the scaling Szeg\"o--Weinberger inequality
\[
\mu_1(\Omega)
\leq \mu_1(B_1)
\left(\frac{\omega_N}{|\Omega|}\right)^{2/N}.
\]
}

{Consequently, by using Corollary~\ref{cor:intro-nonconstant}, every ground state is
nonconstant for every $\nu>0$ whenever
\begin{equation}\label{eq:spectral-volume-condition}
|\Omega|\min\{\lambda_1^{N/2},\lambda_2^{N/2}\}
>
\omega_N\left(\frac{\mu_1(B_1)}{\min\{q-2,\alpha+\beta-2\}}\right)^{N/2}.
\end{equation}}
In the homogeneous case $\alpha+\beta=q$, the energy
comparison~(\ref{alt:constant-energy}) also yields a sufficient
condition in terms of a lower bound on
$|\Omega|\min\{\lambda_1^{N/2},\lambda_2^{N/2}\}$,
whose threshold grows like $\nu^{2/(q-2)}$ as
$\nu\to+\infty$. See Remark~\ref{remark:explicit-homogeneous-condition} for further details.
Therefore, for sufficiently large $\nu$, condition
\eqref{eq:spectral-volume-condition} is less restrictive than
\eqref{explicit homogeneous nonconstant condition}.
\end{remark}

Even when the ground states are semi-trivial, one may still ask whether the system possesses a fully nontrivial critical point minimizing the energy among all such solutions. Our next result gives an affirmative answer for weak cooperation throughout the whole admissible range of exponents.

\begin{theorem}\label{thm:intro-least-energy}
Assume \eqref{eq:hypar}--\eqref{hp exponents}. There exists $\nu_0>0$ such that, for every $0<\nu<\nu_0$, the level $\ell_\nu$ is attained by a fully nontrivial solution of \eqref{eq:general-neumann-system}. The solution may be chosen with both components strictly positive in $\Omega$.
\end{theorem}

No additional relation between the two nonlinear homogeneities $q$ and
$\alpha+\beta$ is required beyond the subcritical or critical assumptions in
\eqref{hp exponents}. When the ground-state level itself is attained by a fully nontrivial solution, there is nothing further to prove. In the complementary regimes, we minimize on the two-constraint Nehari set
\[
\mathcal M_\nu
:=
\left\{
(u,v)\in H:
u,v\not\equiv0,
\left\langle J_\nu'(u,v),(u,0)\right\rangle=0,
\left\langle J_\nu'(u,v),(0,v)\right\rangle=0
\right\},
\]
which excludes the semi-trivial states from the outset. For weak coupling, the corresponding infimum $m_\nu$ is attained and coincides with $\ell_\nu$.

The weak-coupling asymptotics reveal a further distinction
between ground states and fully nontrivial least energy solutions. While the ground-state level always converges to
the lower scalar energy, the limiting behavior of $\ell_\nu$
depends on the interaction exponents.

\begin{proposition}\label{prop:asymptotic-asymmetric-les}
Assume \eqref{eq:hypar}--\eqref{hp exponents} and
$\lambda_1\leq\lambda_2$. Then
\[
g_\nu\longrightarrow L_{\lambda_1}
\qquad\text{as }\nu\to0^+.
\]
Moreover, the following assertions hold.
\begin{resultitems}

\item\label{case:les-both-large} If $\alpha,\beta\geq2$, then
\[
\ell_\nu\longrightarrow
L_{\lambda_1}+L_{\lambda_2}
\qquad\text{as }\nu\to0^+.
\]

\item\label{case:les-asymmetric} If $\lambda_1<\lambda_2$ and
$1<\alpha<2\leq\beta$, then, for all sufficiently
small $\nu>0$,
\[
g_\nu=L_{\lambda_1}<\ell_\nu=m_\nu<L_{\lambda_2},
\]
and
\[
\ell_\nu\longrightarrow L_{\lambda_2}
\qquad\text{as }\nu\to0^+.
\]
Furthermore, if $(u_\nu,v_\nu)$ are positive fully
nontrivial least energy solutions, then
\[
\|u_\nu\|_{\lambda_1}
=O\left(\nu^{\frac1{2-\alpha}}\right),
\]
and, for every sequence $\nu_n\to0^+$, there exist
a subsequence and a positive scalar least energy solution
$w_{\lambda_2}$ such that
\[
(u_{\nu_n},v_{\nu_n})\longrightarrow
(0,w_{\lambda_2})
\quad\text{strongly in }H^1(\Omega)\times H^1(\Omega).
\]

\item\label{case:les-ground} If either $\lambda_1<\lambda_2$ and $1<\beta<2$,
or $\lambda_1=\lambda_2$ and
$\min\{\alpha,\beta\}<2$, then
\[
\ell_\nu=g_\nu\longrightarrow L_{\lambda_1}
\qquad\text{as }\nu\to0^+.
\]

\end{resultitems}
\end{proposition}

Thus, in the asymmetric regime of part~(\ref{case:les-asymmetric}), a higher-energy family of fully nontrivial solutions persists even when the ground state is semi-trivial, and it approaches
the opposite semi-trivial scalar branch as the interaction vanishes.

Table~\ref{tab:weak-coupling} summarizes the main results in the weakly
cooperative regime. Up to interchanging the two components, together with
the exponents $\alpha$ and $\beta$, we may assume that
$\lambda_1\le\lambda_2$, so that $L=L_{\lambda_1}$. We write
$L_i:=L_{\lambda_i}$ for $i=1,2$.

\begin{table}[htbp]
\centering
\small
\renewcommand{\arraystretch}{1.3}
\setlength{\tabcolsep}{4pt}
\begin{tabular}{@{}llllll@{}}
\toprule
Parameters & Exponents & Ground states
& $g_\nu$ & $\lim\limits_{\nu\to0^+}\ell_\nu$ & Results\\
\midrule
$\lambda_1<\lambda_2$
& $\alpha,\beta\ge2$ & Semi-trivial
& $=L_1$ & $L_1+L_2$
& \ref{thm:intro-ground-classification}(\ref{case:gs-semitrivial}), \ref{prop:asymptotic-asymmetric-les}(\ref{case:les-both-large})\\
& $1<\alpha<2\le\beta$ & Semi-trivial
& $=L_1$ & $L_2$
& \ref{thm:intro-ground-classification}(\ref{case:gs-semitrivial}), \ref{prop:asymptotic-asymmetric-les}(\ref{case:les-asymmetric})\\
& $1<\beta<2$ & Fully nontrivial
& $=\ell_\nu<L_1$ & $L_1$
& \ref{thm:intro-ground-classification}(\ref{case:gs-nontrivial}), \ref{prop:asymptotic-asymmetric-les}(\ref{case:les-ground})\\
\midrule
$\lambda_1=\lambda_2$
& $\alpha,\beta\ge2$ & Semi-trivial
& $=L_1$ & $2L_1$
& \ref{thm:intro-ground-classification}(\ref{case:gs-semitrivial}), \ref{prop:asymptotic-asymmetric-les}(\ref{case:les-both-large})\\
& $\min\{\alpha,\beta\}<2$ & Fully nontrivial
& $=\ell_\nu<L_1$ & $L_1$
& \ref{thm:intro-ground-classification}(\ref{case:gs-nontrivial}), \ref{prop:asymptotic-asymmetric-les}(\ref{case:les-ground})\\
\bottomrule
\end{tabular}
\caption{Ground states for sufficiently small $\nu>0$ and limit of the
least-energy level among fully nontrivial solutions as $\nu\to0^+$. In the
fully nontrivial cases, the information on the ground states holds for every
$\nu>0$. The last column refers to
Theorem~\ref{thm:intro-ground-classification} and
Proposition~\ref{prop:asymptotic-asymmetric-les}.}
\label{tab:weak-coupling}
\end{table}
In particular, when $\lambda_1<\lambda_2$, the ground-state
level always converges to the lower scalar energy
$L_{\lambda_1}$ as $\nu\to0^+$. The fully nontrivial least
energy level, however, exhibits three distinct limiting
behaviors. Depending on the interaction exponents, it
converges to the lower scalar energy, to the higher one,
or to the sum of both scalar energies.

The first analytical difficulty is the possible loss of compactness when
$q=2^*$, when $\alpha+\beta=2^*$, or when both nonlinearities are critical. Unlike in the whole space, concentration in a bounded Neumann domain may occur at the boundary, with an energy threshold governed by the sharp half-space Sobolev constant. We combine Cherrier's inequality
\cite{cherrier1984meilleures} with a splitting argument for the nonlinear energies to establish Palais--Smale compactness below explicit thresholds. {The strict Sobolev bound for the scalar critical Neumann problem, in turn related to the positive mean curvature of a suitable boundary point, provides the strict energy inequalities needed to place the relevant minimization levels below those thresholds.} This also explains why the geometry of the boundary, which is largely absent from the subcritical variational theory, becomes relevant in the critical regimes.

A second difficulty comes from the coexistence of the coordinate axes with fully nontrivial states. Minimization on $\mathcal N_\nu$ produces a ground state but does not prevent it from being semi-trivial. To address the fully nontrivial least energy problem, we impose two separate Nehari constraints, thereby retaining information on each component. When $\alpha,\beta\ge2$, bounded constrained families satisfy uniform lower bounds on both component norms for sufficiently small $\nu$. These estimates imply the nonsingularity of the constraint Jacobian, make $\mathcal M_\nu$ a natural constraint on the relevant energy range, and prevent the loss of either component along minimizing sequences.

The asymmetric regime
\[
1<\alpha<2\le\beta
\]
requires a different mechanism. After normalizing the first constraint, the estimates involve the singular factor $\|u\|^{\alpha-2}$ as the first component approaches zero, so the preceding uniform argument cannot be applied near that coordinate axis. Instead, we exploit the strict upper bound
\[
m_\nu<L_{\lambda_2}
\]
and restrict the analysis to a low-energy part of $\mathcal M_\nu$, where the second component remains uniformly away from zero and the constraint is sufficiently regular. A suitably scaled test pair, whose first component is of order
$\nu^{1/(2-\alpha)}$, produces energy strictly below $L_{\lambda_2}$ and is the key to the weak-coupling construction. These arguments differ from the mountain-pass constructions used for several whole-space systems
\cite{AFP,CLSO}: here the two constraints lead directly to a minimization characterization of the fully nontrivial least energy level.

The paper is organized as follows: Section~\ref{sec:preliminaries} collects the analytic preliminaries and, in Subsection~\ref{subsec:semi-trivial}, studies the scalar Neumann problem, the one-constraint Nehari manifold, and the local variational nature of semi-trivial solutions. Section~\ref{sec:ground-states} is devoted to the Palais--Smale analysis, the existence and classification of ground states for weak and strong coupling, and sufficient conditions excluding constant ground states. Finally, Section~\ref{sec:least-energy} develops the two-constraint Nehari approach and establishes the existence and asymptotic behavior of fully nontrivial least energy solutions in the weakly cooperative regime.

\subsection{Notation}
For $ f \in L^p(\Omega) $, $ |f|_p $ represents the $ L^p $-norm of $ f$, while, for $ \lambda > 0 $ and $ f \in H^1(\Omega) $, we define the (equivalent) $ H^1 $-norm as $ \|f\|_\lambda^2 := |\nabla f|_2^2 + \lambda |f|_2^2 $. If $\lambda=1$ we write $\|\cdot\|_1=\|\cdot\|$. We endow the space $H=H^1(\Omega)\times H^1(\Omega)$ with the norm $\|(u,v)\|=\sqrt{\|u\|_{\lambda_1}^2+\|v\|_{\lambda_2}^2}$.

The space $ \mathcal{D}^{1,2}(\mathbb{R}^N) $ is the completion of $ C_c^\infty(\R^N) $ with respect to the norm $ |\nabla u|_2 $. 

\section{Preliminaries}\label{sec:preliminaries}

{We first recall Cherrier's inequality, which will be used to control boundary concentration in the critical cases.}

\begin{lemma}[Cherrier's inequality {\cite{cherrier1984meilleures}}]\label{Cherrier}
Let $\Omega\subset\R^N$ ($N\ge3$) be a bounded domain with $\partial\Omega\in C^1$. 
For each $\varepsilon>0$ there exists $M_{\varepsilon}>0$ such that
\[
|u|_{\frac{2N}{N-2}}\le\left(\frac{2^{2/N}}{S}+\varepsilon\right)^{1/2}|\nabla u|_2+M_\varepsilon|u|_2,
\quad \forall\, u\in H^1(\Omega).
\]
\end{lemma}

Here, $S$ is the best constant for the Sobolev embedding 
$\mathcal{D}^{1,2}(\R^N)\hookrightarrow L^{2^*}(\R^N)$, i.e.
\[
S=\inf_{u\in\mathcal{D}^{1,2}(\R^N)\setminus\{0\}}
\frac{|\nabla u|_2^2}{|u|_{2^*}^2}.
\]

\subsection{Semi-trivial solutions and the Nehari manifold \texorpdfstring{$\mathcal N_\nu$}{Nnu}}\label{subsec:semi-trivial}

{We first analyze the scalar solutions associated with the two coordinate axes, and then use the coupled Nehari manifold to describe their local variational nature.}

Consider 
\begin{equation}\tag{$\mathcal Q_{\lambda}$}\label{scalar eq}
    \begin{cases}
        -\Delta u+\lambda u=|u|^{q-2}u&\text{in $\Omega$,}\\
       \partial_\eta u=0&\text{on $\partial\Omega$,}
    \end{cases}\qquad \lambda>0.
\end{equation}

 Let $\mathcal I_{\lambda}:H^1(\Omega)\to\mathbb{R}$ be the associated energy functional:
\[
\mathcal I_{\lambda}(u)=\frac12\int_\Omega|\nabla u|^2+\frac{\lambda}{2}\int_\Omega u^2-\frac{1}{q}\int_\Omega |u|^{q}.
\]

We denote by $L_{\lambda}$ the least energy level:
\[
L_{\lambda}:=\inf\left\{ \mathcal I_{\lambda}(u):\ u\in H^1(\Omega)\setminus\{0\},\ \mathcal I_{\lambda}'(u)=0 \right\}.
\]

Define also 
\[
C_{S,\lambda}:=\inf_{\substack{u\in H^1(\Omega)\\|u|_{q}=1}}\left(\int_\Omega|\nabla u|^2+\lambda\int_\Omega u^2\right).
\]

{We begin with the scalar minimization problem, since its energy levels provide the natural reference values for the coupled system.}

\begin{theorem}\label{existence semi-trivial}
Let $N\ge 1$ and $q>2$. For every $\lambda>0$, we have:
\begin{resultitems}
    \item\label{case:scalar-subcritical} if $q<2^*$, the  level $C_{S,\lambda}$ is achieved and $L_{\lambda} = \frac{q-2}{2q} C_{S,\lambda}^{\frac{q}{q-2}}$;
    \item\label{case:scalar-critical} if $N\ge 3$ and $q=2^*$, the  level $C_{S,\lambda}$ is achieved and
    \[
    L_{\lambda}=\frac{C_{S,\lambda}^{N/2}}{N} < \frac{S^{N/2}}{2N}.
    \]
\end{resultitems}
{Moreover, the least energy scalar solution may be
chosen strictly positive in $\Omega$.}
\end{theorem}

\begin{proof}
We distinguish the subcritical and the critical case.

\medskip
\noindent
\textbf{Subcritical case: $N\ge 1$, $2<q<2^*$.}

In this case, the existence of a minimizer is standard, since the embedding $H^1(\Omega)\hookrightarrow L^q(\Omega)$ is compact. Hence, there exists $u\in H^1(\Omega)$ such that
\[
 |u|_q = 1 \quad \text{and} \quad \|u\|_\lambda^2 = C_{S,\lambda}.
\]
Then $u$ solves
\[
\begin{cases}
-\Delta u + \lambda u = C_{S,\lambda}  |u|^{q-2}u & \text{in } \Omega,\\
\partial_\eta u = 0 & \text{on } \partial\Omega.
\end{cases}
\]

Setting $v := C_{S,\lambda}^{\frac{1}{q-2}} u$, we obtain a solution of the scalar equation \eqref{scalar eq}. Hence
\[
L_{\lambda}\le\mathcal I_\lambda(v)=\frac{q-2}{2q}\|v\|_\lambda^2=\frac{q-2}{2q}C_{S,\lambda}^{\frac{q}{q-2}}.
\]
Conversely, for any nontrivial solution $u$ of \eqref{scalar eq}, we have that
\[
C_{S,\lambda}\le \frac{\|u\|_\lambda^2}{ |u|_q^{2}}=\|u\|_\lambda^{\frac{2(q-2)}{q}}=\left(\frac{2q}{q-2}\mathcal I_\lambda(u)\right)^{\frac{q-2}{q}}.
\]
By taking the infimum in $u$, the identity follows.

\medskip
\noindent
\textbf{Critical case: $N\ge 3$, $q=2^*$.}

By \cite[Lemmas 2.1 and 2.2]{adimurthimancini1}, there exists a minimizer $u\in H^1(\Omega)$ such that
\[
 |u|_q = 1 \quad \text{and} \quad \|u\|_\lambda^2 = C_{S,\lambda}< \frac{S}{2^{2/N}}.
\]

As before, by scaling $v := C_{S,\lambda}^{\frac{N-2}{4}} u$, we obtain a solution achieving $L_{\lambda}$, and 
\[
L_{\lambda} = \frac{C_{S,\lambda}^{N/2}}{N} < \frac{S^{N/2}}{2N}.
\]

{In either case, replacing a minimizer $u$ for
$C_{S,\lambda}$ by its absolute value $|u|$ preserves its norm and
$L^q$ constraint, and therefore still gives a minimizer.
The nonnegative scalar minimizer solves the Euler--Lagrange equation.
By the strong maximum principle it is strictly positive.}
This concludes the proof.
\end{proof}

{It is convenient to express the same scalar level in terms of its Nehari constraint.}

\begin{proposition}\label{least energy semi-trivial nehari}
For every $\lambda>0$, we have 
\(
L_{\lambda}=\inf_{u\in N_{\lambda}}\mathcal I_{\lambda}(u),
\)
where 
\[
N_{\lambda}=\left\{u\in H^1(\Omega)\setminus\{0\}\ :\ \|u\|_\lambda^2=\int_\Omega|u|^q\right\}.
\]
\end{proposition}

\begin{proof}
First, by the definition of $N_{\lambda}$, we clearly have
\[
L_{\lambda} \ge \inf_{u\in N_{\lambda}} \mathcal I_{\lambda}(u).
\]

Conversely, let $u\in N_{\lambda}$. Then
\[
C_{S,\lambda} \le \frac{\|u\|_\lambda^2}{ |u|_q^2}=\|u\|_\lambda^{\frac{2(q-2)}{q}}.
\]

Therefore,
\[
\mathcal I_{\lambda}(u)
= \frac{1}{2}\|u\|_\lambda^2 - \frac{1}{q}\int_\Omega|u|^q
= \frac{q-2}{2q}\|u\|_\lambda^2
\ge \frac{q-2}{2q} C_{S,\lambda}^{\frac{q}{q-2}}
= L_{\lambda}.
\]

Taking the infimum over $N_{\lambda}$, we conclude that
\[
\inf_{u\in N_{\lambda}} \mathcal I_{\lambda}(u) \ge L_{\lambda},
\]
which yields the desired equality.
\end{proof}

{We will also need an upper bound uniform with respect to the scalar parameter, particularly when comparing constant and nonconstant states.}

\begin{lemma}\label{stima L_lambda}
{Let $2<q\le2^*$ and $\lambda>0$.}
There exists $C>0$ such that 
\[
L_{\lambda}
\le
C\lambda^{\frac{q}{q-2}-\frac N2}.
\]
\end{lemma}

\begin{proof}
\begingroup
If $q=2^*$ (necessarily $N\ge3$), Theorem~\ref{existence semi-trivial}
gives $L_\lambda<S^{N/2}/(2N)$ for every $\lambda>0$.
Since $\frac{q}{q-2}-\frac N2=0$ in this case, the asserted
bound follows with a constant independent of $\lambda$.
We therefore assume $2<q<2^*$ in the remainder of the proof.
\endgroup
{Up to a translation, assume that $\overline{B_r(0)}\subset\Omega$ for some $r>0$. We first consider $\lambda\ge\lambda_0:=r^{-2}$, taking $0<\varepsilon\le r^2$ below.}
Let
\[
\varphi_\varepsilon(x)=
\begin{cases}
\varepsilon^{-\frac N2}\bigl(1-\varepsilon^{-\frac12}|x|\bigr)
& \text{if } |x|\le \sqrt{\varepsilon},\\[2mm]
0
& \text{if } |x|\ge \sqrt{\varepsilon}.
\end{cases}
\]
By \cite[eqs. (2.11)--(2.12)]{lin1988large}, for every \(q\ge 1\) there exist
positive constants \(K_q\) and \(K\), independent of \(\varepsilon\), such that
\begin{equation}\label{stime phi lin-ni-takagi}
\int_\Omega |\varphi_\varepsilon|^q\,dx
=
K_q\varepsilon^{(1-q)\frac N2},
\qquad
\int_\Omega |\nabla\varphi_\varepsilon|^2\,dx
=
K\varepsilon^{-1-\frac N2}.
\end{equation}

Let \(t>0\) be such that \(t\varphi_\varepsilon\in N_\lambda\). Then
\[
t^{q-2}
=
\frac{\|\varphi_\varepsilon\|_\lambda^2}
{|\varphi_\varepsilon|_q^q}.
\]
Using \eqref{stime phi lin-ni-takagi}, we obtain
\[
t^{q-2}
=
\frac{
\varepsilon^{-1-\frac N2}
\bigl(K+\lambda K_2\varepsilon\bigr)}
{K_q\varepsilon^{(1-q)\frac N2}}
=
\frac{K+\lambda K_2\varepsilon}{K_q}
\varepsilon^{\frac{N(q-2)}2-1}.
\]
Therefore
\[
t
=
\left(
\frac{K+\lambda K_2\varepsilon}{K_q}
\right)^{\frac1{q-2}}
\varepsilon^{\frac N2-\frac1{q-2}}.
\]

By Proposition \ref{least energy semi-trivial nehari}, we have
\[
L_\lambda
\le
\mathcal I_\lambda(t\varphi_\varepsilon)=\frac{q-2}{2q}
\left[
\varepsilon^{-1-\frac N2}
\bigl(K+\lambda K_2\varepsilon\bigr)
\right]^{\frac q{q-2}}
\left[
K_q\varepsilon^{(1-q)\frac N2}
\right]^{-\frac2{q-2}}
\]

Therefore, setting
\[
C_q:=
\frac{q-2}{2q}K_q^{-\frac2{q-2}},
\]
we have
\begin{equation}\label{estimate Llambda phi eps}
L_\lambda
\le
\mathcal I_\lambda(t\varphi_\varepsilon)
=
C_q
\bigl(K+\lambda K_2\varepsilon\bigr)^{\frac q{q-2}}
\varepsilon^{\frac N2-\frac q{q-2}}.
\end{equation}
Choosing now
\(
\varepsilon=\frac1\lambda,
\)
from \eqref{estimate Llambda phi eps} we obtain
\[
L_\lambda
\le
C_q
\left(K+\lambda K_2\frac1\lambda\right)^{\frac q{q-2}}
\left(\frac1\lambda\right)^{\frac N2-\frac q{q-2}}.
\]
Hence
\[
L_\lambda
\le
C_q
\left(K+K_2\right)^{\frac q{q-2}}
\lambda^{\frac q{q-2}-\frac N2}.
\]
Therefore, setting
\[
C:=
C_q
\left(K+K_2\right)^{\frac q{q-2}},
\]
we have
\begin{equation*}\label{estimate Llambda lambda}
L_\lambda
\le
C\lambda^{\frac q{q-2}-\frac N2}.
\end{equation*}
{For $0<\lambda<\lambda_0$, the constant solution $w\equiv\lambda^{1/(q-2)}$ gives
\[
L_\lambda\le\frac{q-2}{2q}|\Omega|\lambda^{\frac q{q-2}}
\le C_0\lambda^{\frac q{q-2}-\frac N2},
\qquad C_0:=\frac{q-2}{2q}|\Omega|\lambda_0^{N/2}.
\]
The result follows by replacing $C$ with $\max\{C,C_0\}$.}

\end{proof}

\begin{remark}
One can show that, for \(\lambda>0\) sufficiently large, every least energy
solution is non-constant; see \cite{adimurthimancini1, lin1988large}.
Indeed, by Lemma \ref{stima L_lambda} and Theorem \ref{existence semi-trivial},
there exists a constant \(C>0\), independent of \(\lambda\), such that
\[
L_\lambda
\le
C\lambda^{\frac{q}{q-2}-\frac N2}.
\]
On the other hand, the nonzero constant solutions are
\[
w\equiv \pm \lambda^{\frac1{q-2}},
\]
and their energy is
\[
\mathcal I_\lambda(w)
=
\frac{q-2}{2q}\lambda^{\frac{q}{q-2}}|\Omega|.
\]
Therefore, if \(w\) is any nonzero constant solution, then
\[
\frac{L_\lambda}{\mathcal I_\lambda(w)}
\le
C\lambda^{-\frac N2}\to 0
\qquad\text{as }\lambda\to+\infty.
\]
In particular, for \(\lambda\) sufficiently large,
\[
L_\lambda
<
\mathcal I_\lambda(w).
\]
Hence a least energy solution cannot be constant for every sufficiently large
\(\lambda>0\).
\end{remark}
{We now turn to the coupled functional and establish the basic properties of the Nehari manifold $\mathcal N_\nu$.}

\begin{lemma}\label{nehari manifold 1}
    The set $\mathcal N_\nu$ is a $C^1$-manifold  and it is closed in $H$. Furthermore, $\mathcal N_\nu$ is a natural constraint.
\end{lemma}
\begin{proof}
    Let $\mathcal G:H\to\R$ given by $\mathcal G(u,v)=\langle J_\nu'(u,v),(u,v)\rangle$.
    For each $(u,v)\in\mathcal N_\nu$, we have
    \[
   \|(u,v)\|^2= \|u\|_{\lambda_1}^2+\|v\|_{\lambda_2}^2=\int_\Omega(|u|^q+|v|^q)+\nu(\alpha+\beta)\int_\Omega|u|^\alpha|v|^\beta.
    \]
    A direct computation shows that
    \begin{align*}
   \langle \mathcal G'(u,v),(u,v)\rangle&=2\|u\|_{\lambda_1}^2+2\|v\|_{\lambda_2}^2-q\int_\Omega|u|^q-q\int_\Omega|v|^q-\nu(\alpha+\beta)^2\int_\Omega|u|^\alpha|v|^\beta\\
   &=(2-q)\int_\Omega(|u|^q+|v|^q)+\nu(\alpha+\beta)(2-\alpha-\beta)\int_\Omega|u|^\alpha|v|^\beta<0
    \end{align*}
    for every $(u,v)\in \mathcal N_\nu$ due to the hypotheses \eqref{eq:hypar} and \eqref{hp exponents}.

   Now, let $\{(u_n,v_n)\}\subset \mathcal N_\nu$ be such that
$(u_n,v_n)\to (u,v)$ in $H$.
Since $\mathcal G$ is continuous, we have $\mathcal G(u,v)=0$.
It remains to prove that $(u,v)\neq (0,0)$.

For every $(u_n,v_n)\in\mathcal N_\nu$, we have
\[
\|(u_n,v_n)\|^2
=
\int_\Omega (|u_n|^q+|v_n|^q)
+\nu(\alpha+\beta)\int_\Omega |u_n|^\alpha |v_n|^\beta .
\]
By Sobolev's embeddings and Holder's inequality, there exists $C>0$ such that
\[
\|(u_n,v_n)\|^2
\le
C\|(u_n,v_n)\|^q
+
C|\nu|\|(u_n,v_n)\|^{\alpha+\beta}.
\]
Hence
\[
1
\le
C\|(u_n,v_n)\|^{q-2}
+
C|\nu|\|(u_n,v_n)\|^{\alpha+\beta-2}.
\]
Since $q>2$ and $\alpha+\beta>2$, this implies that
there exists $\rho>0$ such that
\[
\|(u_n,v_n)\|\ge \rho
\]
for every $n$. Therefore $(u,v)\neq (0,0)$.
Consequently $(u,v)\in\mathcal N_\nu$, and $\mathcal N_\nu$ is closed.

Finally, let $(u^*,v^*)\in\mathcal N_\nu$ be a constraint critical point of $J_\nu|_{\mathcal N_\nu}$. Then there exists a real number $\mu\in\R$ such that
\[
J_\nu'(u^*,v^*)-\mu\mathcal G'(u^*,v^*)=0\qquad\text{in $(H)'$}.
\]
Thus, since $(u^*,v^*)\in\mathcal N_\nu$, we get
\[
-\mu\underbrace{\langle\mathcal G'(u^*,v^*),(u^*,v^*)\rangle}_{<0}=0,
\]
 Hence, $\mu=0$ and $(u^*,v^*)\in\mathcal N_\nu$ is a free critical point for $J_\nu$.
\end{proof}

In particular, for every $(u,v)\in\mathcal N_\nu$, we have
\[
\|(u,v)\|^2
=
\int_\Omega (|u|^q+|v|^q)+\nu (\alpha+\beta)\int_\Omega |u|^\alpha |v|^\beta.
\]
Therefore
\[
J_\nu(u,v)=
\frac{q-2}{2q}\int_\Omega (|u|^q+|v|^q)+\nu\frac{\alpha+\beta-2}{2}\int_\Omega |u|^\alpha |v|^\beta .
\]
Since $\nu>0$, $q>2$ and $\alpha+\beta>2$, we obtain
\begin{equation}\label{coercivity}
J_\nu(u,v)
\ge
\kappa_0\left(\int_\Omega (|u|^q+|v|^q)+\nu (\alpha+\beta)\int_\Omega |u|^\alpha |v|^\beta \right)
=
\kappa_0\|(u,v)\|^2,
\end{equation}
where
\[
\kappa_0:=
\min\left\{
\frac{q-2}{2q},
\frac{\alpha+\beta-2}{2(\alpha+\beta)}
\right\}>0.
\]
Consequently, since $\mathcal N_\nu$ is bounded away from the origin, there
exists $\rho=\rho(\nu)>0$ such that
\[
J_\nu(u,v)\ge c\rho^2>0
\qquad
\text{for every }(u,v)\in\mathcal N_\nu .
\]
Moreover, $J_\nu|_{\mathcal N_\nu}$ is coercive in
$H$.

{The radial projection provides a useful way of constructing competitors on this constraint.}

\begin{proposition}\label{projection nehari}
    For every $(u,v)\in H\setminus\{(0,0)\}$, there exists a unique $t^*>0$ such that $(t^*u,t^*v)\in\mathcal N_\nu$ and 
    \[
    J_\nu(t^*u,t^*v)=\max_{t>0}J_\nu(t u,t v).
    \]
\end{proposition}
\begin{proof}
Consider the maximization problem
\[
\max_{t>0} J_\nu(tu,tv)=:\max_{t>0} h(t),
\]
where \(h:(0,+\infty)\to\mathbb R\) is defined by
\[
h(t)
=
\frac{t^2}{2}\|(u,v)\|^2
-\frac{t^q}{q}\int_\Omega (|u|^q+|v|^q)
-\nu t^{\alpha+\beta}\int_\Omega |u|^\alpha |v|^\beta .
\]
Since \(q>2\) and \(\alpha+\beta>2\), and since \(\nu\ge0\), we have
\(
h(t)\to 0 \quad \text{as } t\to0^+,
\)
while
\(
h(t)\to -\infty \quad \text{as } t\to+\infty.
\)
Moreover, \(h(t)>0\) for \(t>0\) sufficiently small. Hence \(h\) admits a global maximizer
\(t^*>0\).

A direct computation gives
\[
h'(t)
=
t\|(u,v)\|^2
-t^{q-1}\int_\Omega (|u|^q+|v|^q)
-\nu(\alpha+\beta)t^{\alpha+\beta-1}
\int_\Omega |u|^\alpha |v|^\beta .
\]
Since \(t^*\) is a maximizer, it is a critical point of \(h\), and therefore
\[
\|(u,v)\|^2
=
(t^*)^{q-2}\int_\Omega (|u|^q+|v|^q)
+\nu(\alpha+\beta)(t^*)^{\alpha+\beta-2}
\int_\Omega |u|^\alpha |v|^\beta .
\]

We now prove that this critical point is unique. Assume by contradiction that
there exists another critical point \(\bar t>0\), with \(\bar t\neq t^*\).
Without loss of generality, suppose that \(\bar t>t^*\). Then, since
\(q>2\), \(\alpha+\beta>2\), and \(\nu\ge0\), the functions
\(t\mapsto t^{q-2}\) and \(t\mapsto t^{\alpha+\beta-2}\) are strictly
increasing on \((0,+\infty)\). Therefore,
\[
\begin{aligned}
\|(u,v)\|^2
&=
(t^*)^{q-2}\int_\Omega (|u|^q+|v|^q)
+\nu(\alpha+\beta)(t^*)^{\alpha+\beta-2}
\int_\Omega |u|^\alpha |v|^\beta \\
&<
\bar t^{\,q-2}\int_\Omega (|u|^q+|v|^q)
+\nu(\alpha+\beta)\bar t^{\,\alpha+\beta-2}
\int_\Omega |u|^\alpha |v|^\beta \\
&=
\|(u,v)\|^2,
\end{aligned}
\]
where in the last equality we used that \(\bar t\) is also a critical point of
\(h\). This is impossible. Hence \(\bar t=t^*\), and the critical point is
unique.

Consequently, there exists a unique \(t^*>0\) such that
\(
(t^*u,t^*v)\in\mathcal N_\nu.
\)
\end{proof}

{With the radial characterization at hand, we can examine the energy geometry near the semi-trivial states.}

\begin{theorem}\label{thm:semi-trivial-nature}
Let $w_{\lambda_1}$ be a least energy solution of the scalar problem \eqref{scalar eq} with $\lambda=\lambda_1$. Then the nature of the semi-trivial solution $(w_{\lambda_1},0)$ as a critical point of $J_\nu$ constrained on $\mathcal N_\nu$ is characterized as follows:

\begin{resultitems}
\item\label{case:local-minimum} If 
\[
\text{either } \beta>2 \quad \text{or} \quad 
\begin{cases}
\beta=2,\\
\nu \text{ is sufficiently small},
\end{cases}
\]
then $(w_{\lambda_1},0)$ is a local minimum point of $J_\nu$ on $\mathcal N_\nu$.

\item\label{case:saddle} If 
\[
\text{either } \beta<2 \quad \text{or} \quad 
\begin{cases}
\beta=2,\\
\nu \text{ is sufficiently large},
\end{cases}
\]
then $(w_{\lambda_1},0)$ is a saddle point of $J_\nu$ on $\mathcal N_\nu$.
\end{resultitems}

Analogous statements hold for $(0,w_{\lambda_2})$ with $\alpha$ in place of $\beta$.
\end{theorem}

\begin{proof}
We prove the result for the semi-trivial solution
\((w_{\lambda_1},0)\). The proof for \((0,w_{\lambda_2})\) is analogous.

Let \((w_{\lambda_1}+\phi,\psi)\in\mathcal N_\nu\) be sufficiently close to
\((w_{\lambda_1},0)\) in \(H\). In particular,
\(w_{\lambda_1}+\phi\neq0\). Let \(t(\phi,\psi)>0\) be the unique number such
that
\[
t(\phi,\psi)(w_{\lambda_1}+\phi)\in N_{\lambda_1}.
\]
Equivalently,
\[
t(\phi,\psi)^{q-2}
=
\frac{\|w_{\lambda_1}+\phi\|_{\lambda_1}^2}
{|w_{\lambda_1}+\phi|_q^q}.
\]
Since \((w_{\lambda_1}+\phi,\psi)\in\mathcal N_\nu\), we have
\[
\begin{aligned}
\|w_{\lambda_1}+\phi\|_{\lambda_1}^2
&=
|w_{\lambda_1}+\phi|_q^q
-\|\psi\|_{\lambda_2}^2
+|\psi|_q^q  +\nu(\alpha+\beta)
\int_\Omega |w_{\lambda_1}+\phi|^\alpha |\psi|^\beta .
\end{aligned}
\]
Therefore
\begin{equation}\label{eq:t-explicit}
t(\phi,\psi)^{q-2}
=
1-
\frac{
\|\psi\|_{\lambda_2}^2
-|\psi|_q^q
-\nu(\alpha+\beta)
\displaystyle\int_\Omega |w_{\lambda_1}+\phi|^\alpha|\psi|^\beta
}
{|w_{\lambda_1}+\phi|_q^q}.
\end{equation}
Since \(w_{\lambda_1}+\phi\to w_{\lambda_1}\) in \(H^1(\Omega)\), we have
\[
|w_{\lambda_1}+\phi|_q^q\to |w_{\lambda_1}|_q^q>0.
\]
Hence the quotient appearing in \eqref{eq:t-explicit} tends to zero as
\((\phi,\psi)\to(0,0)\).

We now compare \(J_\nu(w_{\lambda_1}+\phi,\psi)\) with the scalar energy of
\(t(\phi,\psi)(w_{\lambda_1}+\phi)\). A direct computation gives
\[
\begin{aligned}
J_\nu(w_{\lambda_1}+\phi,\psi)
-
J_\nu(t(\phi,\psi)(w_{\lambda_1}+\phi),0)
&=
\frac12\bigl(1-t(\phi,\psi)^2\bigr)
\|w_{\lambda_1}+\phi\|_{\lambda_1}^2
-\frac1q\bigl(1-t(\phi,\psi)^q\bigr)
|w_{\lambda_1}+\phi|_q^q
\\
&\quad
+\frac12\|\psi\|_{\lambda_2}^2
-\frac1q|\psi|_q^q
-\nu\int_\Omega |w_{\lambda_1}+\phi|^\alpha|\psi|^\beta .
\end{aligned}
\]
Using \eqref{eq:t-explicit} and Taylor's formula, the first two
terms in the right-hand side are of quadratic order with respect to the
quotient in \eqref{eq:t-explicit}. More precisely,
{\footnotesize
\[
\begin{aligned}
&\frac12\bigl(1-t(\phi,\psi)^2\bigr)
\|w_{\lambda_1}+\phi\|_{\lambda_1}^2
-\frac1q\bigl(1-t(\phi,\psi)^q\bigr)
|w_{\lambda_1}+\phi|_q^q
=
O\left(
\left[
\frac{
\|\psi\|_{\lambda_2}^2
-|\psi|_q^q
-\nu(\alpha+\beta)
\displaystyle\int_\Omega |w_{\lambda_1}+\phi|^\alpha|\psi|^\beta
}
{|w_{\lambda_1}+\phi|_q^q}
\right]^2
\right).
\end{aligned}
\]
}
Consequently,
{\footnotesize
\begin{equation}\label{eq:key-expansion-semitrivial}
\begin{aligned}
J_\nu(w_{\lambda_1}+\phi,\psi)
-
J_\nu(t(\phi,\psi)(w_{\lambda_1}+\phi),0)
&=
\frac12\|\psi\|_{\lambda_2}^2
-\frac1q|\psi|_q^q
-\nu\int_\Omega |w_{\lambda_1}+\phi|^\alpha|\psi|^\beta
\\
&\quad
+
O\left(
\left[
\frac{
\|\psi\|_{\lambda_2}^2
-|\psi|_q^q
-\nu(\alpha+\beta)
\displaystyle\int_\Omega |w_{\lambda_1}+\phi|^\alpha|\psi|^\beta
}
{|w_{\lambda_1}+\phi|_q^q}
\right]^2
\right).
\end{aligned}
\end{equation}
}
This is the basic expansion.

Assume first that \(\beta>2\). By the Sobolev embedding and Hölder's
inequality,
\[
|\psi|_q^q=o(\|\psi\|_{\lambda_2}^2)
\]
and
\[
\int_\Omega |w_{\lambda_1}+\phi|^\alpha|\psi|^\beta
=
o(\|\psi\|_{\lambda_2}^2)
\qquad\text{as }(\phi,\psi)\to(0,0).
\]
Moreover, the remainder term in \eqref{eq:key-expansion-semitrivial} is
\(o(\|\psi\|_{\lambda_2}^2)\). Therefore
\[
\begin{aligned}
&J_\nu(w_{\lambda_1}+\phi,\psi)
-
J_\nu(t(\phi,\psi)(w_{\lambda_1}+\phi),0)
=
\frac12\|\psi\|_{\lambda_2}^2
+
o(\|\psi\|_{\lambda_2}^2).
\end{aligned}
\]
Hence, for \((w_{\lambda_1}+\phi,\psi)\in\mathcal N_\nu\) sufficiently close
to \((w_{\lambda_1},0)\),
\[
J_\nu(w_{\lambda_1}+\phi,\psi)
\ge
J_\nu(t(\phi,\psi)(w_{\lambda_1}+\phi),0).
\]
Since \(t(\phi,\psi)(w_{\lambda_1}+\phi)\in N_{\lambda_1}\) and
\(w_{\lambda_1}\) is a least energy solution of the scalar problem, we also
have
\[
J_\nu(t(\phi,\psi)(w_{\lambda_1}+\phi),0)
=
\mathcal I_{\lambda_1}(t(\phi,\psi)(w_{\lambda_1}+\phi))
\ge
\mathcal I_{\lambda_1}(w_{\lambda_1})
=
J_\nu(w_{\lambda_1},0).
\]
Thus
\[
J_\nu(w_{\lambda_1}+\phi,\psi)\ge J_\nu(w_{\lambda_1},0),
\]
and \((w_{\lambda_1},0)\) is a local minimum point of
\(J_\nu|_{\mathcal N_\nu}\).

Assume now that \(\beta=2\), and define
\[
\Lambda_1
:=
\inf_{\varphi\in H^1(\Omega)\setminus\{0\}}
\frac{\|\varphi\|_{\lambda_2}^2}
{\displaystyle\int_\Omega |w_{\lambda_1}|^\alpha \varphi^2}.
\]
By the Sobolev embedding and the assumption \(\alpha+2\le 2^*\), one has
\(\Lambda_1>0\).

Moreover,
\[
\int_\Omega |w_{\lambda_1}+\phi|^\alpha\psi^2
=
\int_\Omega |w_{\lambda_1}|^\alpha\psi^2
+
o(\|\psi\|_{\lambda_2}^2)
\qquad\text{as }(\phi,\psi)\to(0,0).
\]
Hence \eqref{eq:key-expansion-semitrivial} gives
\[
\begin{aligned}
&J_\nu(w_{\lambda_1}+\phi,\psi)
-
J_\nu(t(\phi,\psi)(w_{\lambda_1}+\phi),0)
=
\frac12\|\psi\|_{\lambda_2}^2
-
\nu\int_\Omega |w_{\lambda_1}|^\alpha\psi^2
+
o(\|\psi\|_{\lambda_2}^2).
\end{aligned}
\]

If \(\nu<\Lambda_1/2\), then
\[
\frac12\|\psi\|_{\lambda_2}^2
-
\nu\int_\Omega |w_{\lambda_1}|^\alpha\psi^2
\ge
\left(\frac12-\frac{\nu}{\Lambda_1}\right)
\|\psi\|_{\lambda_2}^2.
\]
Therefore, for \((w_{\lambda_1}+\phi,\psi)\in\mathcal N_\nu\) sufficiently
close to \((w_{\lambda_1},0)\),
\[
J_\nu(w_{\lambda_1}+\phi,\psi)
\ge
J_\nu(t(\phi,\psi)(w_{\lambda_1}+\phi),0)
\ge
J_\nu(w_{\lambda_1},0).
\]
Thus \((w_{\lambda_1},0)\) is a local minimum point of
\(J_\nu|_{\mathcal N_\nu}\).

If \(\nu>\Lambda_1/2\), then there exists
\(\psi_0\in H^1(\Omega)\setminus\{0\}\) such that
\[
\frac12\|\psi_0\|_{\lambda_2}^2
-
\nu\int_\Omega |w_{\lambda_1}|^\alpha\psi_0^2<0.
\]
For \(s>0\) small, let \(\tau_s>0\) be the unique number such that
\[
(\tau_s w_{\lambda_1},\tau_s s\psi_0)\in\mathcal N_\nu.
\]
Since \(w_{\lambda_1}\in N_{\lambda_1}\), it follows from the Nehari identity
that \(\tau_s\to1\) as \(s\to0^+\). Applying
\eqref{eq:key-expansion-semitrivial} to
\((\tau_s w_{\lambda_1},\tau_s s\psi_0)\), and observing that the scalar
projection of \(\tau_s w_{\lambda_1}\) onto \(N_{\lambda_1}\) is exactly
\(w_{\lambda_1}\), we obtain
\[
\begin{aligned}
&J_\nu(\tau_s w_{\lambda_1},\tau_s s\psi_0)
-
J_\nu(w_{\lambda_1},0)
=
s^2
\left[
\frac12\|\psi_0\|_{\lambda_2}^2
-
\nu\int_\Omega |w_{\lambda_1}|^\alpha\psi_0^2
\right]
+
o(s^2).
\end{aligned}
\]
The coefficient of \(s^2\) is negative. Hence
\[
J_\nu(\tau_s w_{\lambda_1},\tau_s s\psi_0)
<
J_\nu(w_{\lambda_1},0)
\]
for \(s>0\) sufficiently small. Therefore \((w_{\lambda_1},0)\) has a
descending direction on \(\mathcal N_\nu\).

Assume finally that \(\beta<2\). Choose
\(\psi_0\in H^1(\Omega)\setminus\{0\}\) such that
\[
\int_\Omega |w_{\lambda_1}|^\alpha|\psi_0|^\beta>0.
\]
For \(s>0\) small, let \(\tau_s>0\) be the unique number such that
\[
(\tau_s w_{\lambda_1},\tau_s s\psi_0)\in\mathcal N_\nu.
\]
Again, \(\tau_s\to1\) as \(s\to0^+\). Moreover, the scalar projection of
\(\tau_s w_{\lambda_1}\) onto \(N_{\lambda_1}\) is \(w_{\lambda_1}\).
Using \eqref{eq:key-expansion-semitrivial}, we obtain
\[
\begin{aligned}
&J_\nu(\tau_s w_{\lambda_1},\tau_s s\psi_0)
-
J_\nu(w_{\lambda_1},0)
\\
&=
\frac{s^2}{2}\|\psi_0\|_{\lambda_2}^2
-
\frac{s^q}{q}|\psi_0|_q^q
-
\nu s^\beta
\int_\Omega |w_{\lambda_1}|^\alpha|\psi_0|^\beta
+
o(s^\beta).
\end{aligned}
\]
Since \(\beta<2<q\), the leading term is
\[
-\nu s^\beta
\int_\Omega |w_{\lambda_1}|^\alpha|\psi_0|^\beta,
\]
which is strictly negative. Therefore
\[
J_\nu(\tau_s w_{\lambda_1},\tau_s s\psi_0)
<
J_\nu(w_{\lambda_1},0)
\]
for \(s>0\) sufficiently small. Hence \((w_{\lambda_1},0)\) has a descending
direction on \(\mathcal N_\nu\).

In the cases \(\beta<2\), and \(\beta=2\) with \(\nu>\Lambda_1/2\), we have
constructed points of \(\mathcal N_\nu\) arbitrarily close to
\((w_{\lambda_1},0)\) with energy strictly below \(J_\nu(w_{\lambda_1},0)\).
On the other hand, along the scalar component the point \(w_{\lambda_1}\) is
a minimizer of \(\mathcal I_{\lambda_1}\) on \(N_{\lambda_1}\). Therefore
\((w_{\lambda_1},0)\) is a saddle point of \(J_\nu|_{\mathcal N_\nu}\).

The proof for \((0,w_{\lambda_2})\) is identical, with \(\alpha\) in place of
\(\beta\).
\end{proof}

\section{Existence of ground state solutions}\label{sec:ground-states}

{The results of the preceding section allow us to minimize on $\mathcal N_\nu$. We first obtain an unconstrained Palais--Smale sequence, before addressing compactness.}

\begin{proposition}\label{prop:ps-sequence-cnu}
Let $c_\nu=\inf_{\mathcal N_\nu}J_\nu>0$. There exists a bounded Palais-Smale sequence $\{(u_n,v_n)\}\subset\mathcal N_\nu$ for $J_\nu$ at level $c_\nu>0$.
\end{proposition}
\begin{proof}
Let $\{(u_n,v_n)\}\subset\mathcal N_\nu$ be a minimizing sequence for $J_\nu|_{\mathcal N_\nu}$. Since $J_\nu|_{\mathcal N_\nu}$ is coercive by \eqref{coercivity}, we have that $\{(u_n,v_n)\}$ is bounded in $H$. Moreover, by Ekeland's Variational Principle \cite{ekeland1974variational}, we can assume that there exists a sequence $\{\mu_n\}\subset\R$ such that
\[
\langle J_\nu'(u_n,v_n),(\varphi_1,\varphi_2)\rangle-\mu_n\langle\mathcal G'(u_n,v_n),(\varphi_1,\varphi_2)\rangle=o(1),
\]
 as $n\to+\infty$ and for every $(\varphi_1,\varphi_2)\in H$,
where $\mathcal G$ is defined in Lemma \ref{nehari manifold 1}. Taking $(\varphi_1,\varphi_2)=(u_n,v_n)$, we obtain
\[
-\mu_n\langle\mathcal G'(u_n,v_n),(u_n,v_n)\rangle=o(1).
\]
Moreover, by Lemma \ref{nehari manifold 1}, we deduce that there exists $\rho>0$ (independent of $n$) such that
\[
\int_\Omega(|u_n|^q+|v_n|^q)+\nu(\alpha+\beta)\int_\Omega|u_n|^\alpha|v_n|^\beta=\|(u_n,v_n)\|^2\ge\rho^2,
\]
and
\[
\langle\mathcal G'(u_n,v_n),(u_n,v_n)\rangle\le-\min\{q-2,\alpha+\beta-2\}\rho^2<0.
\]
Thus, $\mu_n=o(1)$ as $n\to+\infty$ and $\{(u_n,v_n)\}$ is a Palais-Smale sequence for $J_\nu$ at level $c_\nu$. Furthermore, $c_\nu>0$ by \eqref{coercivity}.
\end{proof}

{To handle critical mixed interactions, we require a splitting formula analogous to the Brezis--Lieb lemma.}

\begin{lemma}\label{BL-interaction term}
  Assume that $N\ge3$, $\alpha,\beta>1$ and $\alpha+\beta=2^*$.
    Let $\{(u_n,v_n)\}\subset H$ be a (bounded) sequence in $H$ such that $u_n\wto u$ and $v_n\wto v$ in $H^1(\Omega)$. Then, up to a subsequence, we have that
    \[
    \int_\Omega|u_n|^\alpha|v_n|^\beta=\int_\Omega|u_n-u|^\alpha|v_n-v|^\beta+\int_\Omega|u|^\alpha|v|^\beta+o(1)\qquad\text{as $n\to+\infty$.}
    \]
\end{lemma}
\begin{proof}
    Since $\{(u_n,v_n)\}$ is bounded in $H$, up to a subsequence, we have that $u_n\to u$ and $v_n\to v$ a.e. in $\Omega$, and $u_n\to u$ in $L^{\alpha}(\Omega)$ and $v_n\to v$ in $L^{\beta}(\Omega)$. Let $\varepsilon>0$, by \cite[Lemma A.1]{CLapp2019DCDS}, there exists $C>0$ such that
    \begin{align*}
        \left| |u_n|^\alpha|v_n|^\beta-|u_n-u|^\alpha|v_n-v|^\beta
        \right|&\le\varepsilon|u_n-u|^\alpha|v_n-v|^\beta+C
        \left(
        |u_n-u|^\alpha|v|^\beta+|u|^\alpha|v_n-v|^\beta+|u|^\alpha|v|^\beta
        \right).
    \end{align*}
    Thus, $w_n\le (C+1)|u|^\alpha|v|^\beta \in L^1(\Omega)$, where 
    \[
    w_n:=
    \left| |u_n|^\alpha|v_n|^\beta-|u_n-u|^\alpha|v_n-v|^\beta-|u|^\alpha|v|^\beta \right|-\varepsilon|u_n-u|^\alpha|v_n-v|^\beta-C
        \left(
        |u_n-u|^\alpha|v|^\beta+|u|^\alpha|v_n-v|^\beta
        \right)
       .
    \]
    Since $w_n\to0$ a.e. in $\Omega$, we conclude that $\max\{w_n,0\}\to0$ in $L^1(\Omega)$.

    On the other hand, $|u_n-u|^{\alpha}\wto0$ in $L^{\frac{2^*}{\alpha}}$ and $|v_n-v|^{\beta}\wto0$ in $L^{\frac{2^*}{\beta}}(\Omega)$, $|u|^{\alpha}\in L^{\frac{2^*}{\alpha}}(\Omega)$ and $|v|^\beta\in L^{\frac{2^*}{\beta}}$, up to a further subsequence. Therefore, since $\frac{\alpha}{2^*}+\frac{\beta}{2^*}=1$, we obtain
    \[
    \int_\Omega|u|^\alpha|v_n-v|^\beta\to0\quad\text{and}\quad \int_\Omega |u_n-u|^\alpha|v|^\beta\to0\qquad\text{as $n\to+\infty$.}
    \]
    Hence,
    \begin{align*}
        &\int_\Omega\left| |u_n|^\alpha|v_n|^\beta-|u_n-u|^\alpha|v_n-v|^\beta-|u|^\alpha|v|^\beta \right|\\
        &\quad\le\varepsilon\int_\Omega |u_n-u|^\alpha|v_n-v|^\beta+C\int_\Omega\left(|u|^\alpha|v_n-v|^\beta+|u_n-u|^\alpha|v|^\beta
        \right)+\int_\Omega\max\{w_n,0\}\\
        &\quad\le\widetilde C\varepsilon,
    \end{align*}
    for $n$ large enough and for some $\widetilde C>0$.
\end{proof}

{Together with Cherrier's inequality, this splitting yields explicit compactness thresholds in all three critical regimes.}

\begin{theorem}\label{thm:compactness-ps}
Let $\{(u_n,v_n)\}\subset H$ be a Palais-Smale sequence for $J_\nu$ at level $c$.
\begin{resultitems}
\item\label{case:ps-subcritical} If $N\ge1$ and $2<q,\alpha+\beta<2^*$ the functional satisfies the $(PS)_c$-condition for every $c\in\R$.
\item\label{case:ps-critical} if $N\ge3$ and either $q=2^*$ or $\alpha+\beta=2^*$ the functional satisfies the $(PS)_c$-condition whenever
\[
c<
\begin{cases}
\displaystyle
\frac{S^{N/2}}{2N}
&\text{if $q=2^*$ and $\alpha+\beta<2^*$}\\[1.2em]
\displaystyle
\frac{S^{N/2}}{N}
\left[
2^*\nu\,2^{\frac{2}{N-2}}
\left(\frac{\alpha}{2^*}\right)^{\alpha/2}
\left(\frac{\beta}{2^*}\right)^{\beta/2}
\right]^{-\frac{N-2}{2}}
&\text{if $q<2^*$ and $\alpha+\beta=2^*$,}\\[1.2em]
\displaystyle
\frac{S^{N/2}}{N}
\left[
2^{\frac{2}{N-2}}M_{\alpha,\beta,\nu}
\right]^{-\frac{N-2}{2}}
&\text{if $q=\alpha+\beta=2^*$,}
\end{cases}
\]
where \[
M_{\alpha,\beta,\nu}
:=
\max_{s\in[0,1]}
\left[
s^{\frac{N}{N-2}}
+
(1-s)^{\frac{N}{N-2}}
+
2^*\nu s^{\alpha/2}(1-s)^{\beta/2}
\right].
\] 

\end{resultitems}
\end{theorem}
\begin{proof}

Let $\{(u_n,v_n)\}$ be a Palais-Smale sequence for $J_\nu$ at level $c$. Since $\{J_\nu(u_n,v_n)\}$ is bounded in $\R$ and $J_\nu'(u_n,v_n)\to0$ as $n\to+\infty$, we have
\begin{align*}
 C(1+\|(u_n,v_n)\|)&\ge J_\nu(u_n,v_n)-\frac1d\langle J_\nu'(u_n,v_n),(u_n,v_n)\rangle\\
&=\left(\frac12-\frac1d\right)\|(u_n,v_n)\|^2+\left(\frac1d-\frac1q\right)\int_\Omega(|u_n|^q+|v_n|^q)\\
&\quad+\nu\left(\frac{\alpha+\beta}{d}-1\right)\int_\Omega|u_n|^\alpha|v_n|^\beta\ge\frac{d-2}{2d}\|(u_n,v_n)\|^2,
\end{align*}
where $C>0$ and $2<d\le\min\{q,\alpha+\beta\}$. 

In particular, $\{(u_n,v_n)\}$ is bounded in $H$. Hence, up to a subsequence, there exists $(u,v)\in H$ such that
\[
u_n\rightharpoonup u,\qquad v_n\rightharpoonup v
\quad\text{in }H^1(\Omega),
\]
and
\[
u_n\to u,\qquad v_n\to v
\quad\text{strongly in }L^p(\Omega),\qquad 1\le p<2^*.
\]
If $N\ge3$, we also have weak convergence in $L^{2^*}(\Omega)$. Passing to the limit in the weak formulation, using almost everywhere convergence along a subsequence and the boundedness of the nonlinear terms in the corresponding dual Lebesgue spaces, we obtain $J_\nu'(u,v)=0$.

(\ref{case:ps-subcritical}) If $2<q,\alpha+\beta<2^*$, we deduce that 
\[
o(1)=\langle J_\nu'(u_n,v_n)-J_\nu'(u,v),(u_n-u,v_n-v)\rangle=\|(u_n-u,v_n-v)\|^2+o(1),
\]
and the Palais-Smale condition follows.

(\ref{case:ps-critical})  We now consider the critical cases, namely when either $q=2^*$ or
$\alpha+\beta=2^*$. Set
\[
\theta_n:=u_n-u,\qquad \sigma_n:=v_n-v.
\]

By the Brezis--Lieb Lemma \cite{brezis1983relation}, if $q=2^*$, 
\begin{equation}\label{BL-q}
\int_\Omega |u_n|^{2^*}
=
\int_\Omega |u|^{2^*}
+
\int_\Omega |\theta_n|^{2^*}
+
o(1),
\end{equation}
and
\begin{equation}\label{BL-q-v}
\int_\Omega |v_n|^{2^*}
=
\int_\Omega |v|^{2^*}
+
\int_\Omega |\sigma_n|^{2^*}
+
o(1).
\end{equation}

Similarly, when $\alpha+\beta=2^*$ and from Lemma \ref{BL-interaction term}, 
\begin{equation}\label{BL-mixed}
\int_\Omega |u_n|^\alpha |v_n|^\beta
=
\int_\Omega |u|^\alpha |v|^\beta
+
\int_\Omega |\theta_n|^\alpha |\sigma_n|^\beta
+
o(1).
\end{equation}
Passing to a subsequence, we may assume that the following limits are finite:
\[\xi_1:=\lim_{n\to+\infty}\int_{\Omega}|\nabla\theta_{n}|^2,\qquad \xi_2:=\lim_{n\to+\infty}\int_{\Omega}|\nabla\sigma_{n}|^2.\]

Now, we split into three cases.

\textbf{Case 1}: $q=2^*$ and $\alpha+\beta<2^*$. Under these assumptions, we obtain 
\[
\int_\Omega |\theta_n|^\alpha |\sigma_n|^\beta
=
o(1),\quad\text{as $n\to+\infty$}.
\]
Moreover, since $\langle J_\nu'(u,v),(u,v)\rangle=0$, $\langle J_\nu'(u_n,v_n),(u_n,v_n)\rangle=o(1)$ and by \eqref{BL-q}-\eqref{BL-q-v}, we have
\[
\|(u,v)\|^2=\int_\Omega(|u|^q+|v|^q)+\nu(\alpha+\beta)\int_\Omega|u|^\alpha|v|^\beta,
\] 
\[
 \|(u_n,v_n)\|^2=\int_\Omega(|u_n|^q+|v_n|^q)+\nu(\alpha+\beta)\int_\Omega|u_n|^\alpha|v_n|^\beta+o(1),
\]
\begin{equation}\label{condition errors}
\begin{aligned}
\langle J_\nu'(\theta_n,\sigma_n),(\theta_n,\sigma_n)\rangle&=\|(\theta_n,\sigma_n)\|^2-\int_\Omega(|\theta_n|^q+|\sigma_n|^q)+o(1)\\
&=\| (u_n,v_n)\|^2 {-} \| (u,v)\|^2-\int_\Omega (|u_n|^q-|u|^q)\\
&\quad-\int_\Omega (|v_n|^q-|v|^q)+o(1)=o(1)
\end{aligned}
\end{equation}
as $n\to+\infty$. Thus,
\begin{equation}\label{stima c}
\begin{aligned}
c+o(1)&=J_\nu(u_n,v_n)=\frac12\|(u_n,v_n)\|^2-\frac1q\int_\Omega(|u_n|^q+|v_n|^q)-\nu\int_\Omega|u_n|^\alpha|v_n|^\beta\\
&=\left(\frac12-\frac{1}{\alpha+\beta}\right)\|(u_n,v_n)\|^2+\left(\frac{1}{\alpha+\beta}-\frac 1q\right)\int_\Omega(|u_n|^q+|v_n|^q)+o(1)\\
&=\left(\frac12-\frac{1}{\alpha+\beta}\right)\|(u,v)\|^2+\left(\frac{1}{\alpha+\beta}-\frac 1q\right)\int_\Omega(|u|^q+|v|^q)\\
&\quad+\left(\frac12-\frac{1}{\alpha+\beta}\right)\|(\theta_n,\sigma_n)\|^2+\left(\frac{1}{\alpha+\beta}-\frac 1q\right)\int_\Omega(|\theta_n|^q+|\sigma_n|^q)\\
&{\underbrace{\ge}_{\eqref{condition errors}}}\left(\frac12-\frac1q\right)\|(\theta_n,\sigma_n)\|^2+o(1)=\frac{1}{N}\|(\theta_n,\sigma_n)\|^2+o(1)=\frac{\xi_1+\xi_2}{N}+o(1).
\end{aligned}
\end{equation}
On the other hand, by \eqref{condition errors} and Cherrier's inequality, Lemma \ref{Cherrier}, for every $\varepsilon>0$ we get

\begin{align*}
|\nabla\theta_n|_2^2+|\nabla\sigma_n|_2^2&=\int_\Omega|\theta_n|^q+\int_\Omega|\sigma_n|^q+o(1)\\
&\le\left(\frac{2^{2/N}}{S}+\varepsilon\right)^{q/2}|\nabla \theta_n|_2^q+\left(\frac{2^{2/N}}{S}+\varepsilon\right)^{q/2}|\nabla \sigma_n|_2^q+o(1)\\
&=\left(\frac{2^{2/N}}{S}+\varepsilon\right)^{
\frac{N}{N-2}
}\left[
\left(
\int_\Omega|\nabla\theta_n|^2
\right)^{\frac{N}{N-2}}
+\left(
\int_\Omega|\nabla\sigma_n|^2
\right)^{\frac{N}{N-2}}
\right]+o(1).
\end{align*}
Therefore, 
\[
\xi_1+\xi_2\le\left(\frac{2^{2/N}}{S}+\varepsilon\right)^{
\frac{N}{N-2}
}\left[\xi_1^{
\frac{N}{N-2}
}+\xi_2^{
\frac{N}{N-2}
}\right]\le \left(\frac{2^{2/N}}{S}+\varepsilon\right)^{
\frac{N}{N-2}
}\left[\xi_1+\xi_2\right]^{
\frac{N}{N-2}
}.
\]
Assume by contradiction that $\xi_1+\xi_2>0$. Then, for $\varepsilon>0$ small enough, we get
\[
\xi_1+\xi_2\ge\frac{S^{N/2}}{2},
\]
which, by \eqref{stima c}, implies $c\ge\frac{S^{N/2}}{2N}$, contradicting the assumption.

\textbf{Case 2}: $q<2^*$ and $\alpha+\beta=2^*$. Under these assumptions, we obtain
\[
\int_\Omega|\theta_n|^q=o(1),\quad \int_\Omega|\sigma_n|^q=o(1)\qquad\text{as $n\to+\infty$.}
\]
Reasoning as in the Case 1, we can show that
\begin{equation}\label{condition errors2}
\|(\theta_n,\sigma_n)\|^2-\nu(\alpha+\beta)\int_\Omega|\theta_n|^\alpha|\sigma_n|^\beta=o(1),
\end{equation}
and 
\begin{equation}\label{energy estimate 2}
\begin{aligned}
c+o(1)&=J_\nu(u_n,v_n)=\frac12\|(u_n,v_n)\|^2-\frac1q\int_\Omega(|u_n|^q+|v_n|^q)-\nu\int_\Omega|u_n|^\alpha|v_n|^\beta\\
&\ge\frac12\|(\theta_n,\sigma_n)\|^2-\nu\int_\Omega|\theta_n|^\alpha|\sigma_n|^\beta+o(1)\\
&=\left(\frac{1}{2}-\frac{1}{\alpha+\beta}\right)\|(\theta_n,\sigma_n)\|^2+o(1)=\frac{\xi_1+\xi_2}{N}+o(1)\quad \text{as $n\to+\infty$.}
\end{aligned}
\end{equation}

On the other hand, by \eqref{condition errors2} and Cherrier's inequality,
Lemma \ref{Cherrier}, for every $\varepsilon>0$ we get
\begin{align*}
|\nabla\theta_n|_2^2+|\nabla\sigma_n|_2^2
&=
\nu(\alpha+\beta)\int_\Omega |\theta_n|^\alpha|\sigma_n|^\beta+o(1)\\
&\le
\nu 2^*
|\theta_n|_{2^*}^{\alpha}
|\sigma_n|_{2^*}^{\beta}
+o(1)\\
&\le
\nu 2^*
\left(\frac{2^{2/N}}{S}+\varepsilon\right)^{\frac{\alpha}{2}}
|\nabla\theta_n|_2^\alpha
\left(\frac{2^{2/N}}{S}+\varepsilon\right)^{\frac{\beta}{2}}
|\nabla\sigma_n|_2^\beta
+o(1)\\
&=
\nu 2^*
\left(\frac{2^{2/N}}{S}+\varepsilon\right)^{\frac{2^*}{2}}
|\nabla\theta_n|_2^\alpha
|\nabla\sigma_n|_2^\beta
+o(1).
\end{align*}
Passing to the limit as $n\to+\infty$, we obtain

\[
\xi_1+\xi_2\le 2^*\nu\left(\frac{2^{2/N}}{S}+\varepsilon\right)^{\frac{N}{N-2}}\xi_1^{\frac{\alpha}{2}}\xi_2^{\frac\beta 2}
\]

Now we estimate the mixed term. Since
\[
\max_{s_1,s_2>0}\frac{s_1^{\frac{\alpha}{2}}s_2^{\frac\beta 2}}{(s_1+s_2)^{\frac{N}{N-2}}}=\max_{s_1+s_2=1}s_1^{\frac{\alpha}{2}}s_2^{\frac\beta 2}=\left(\frac{\alpha}{2^*}\right)^{\frac{\alpha}{2}}
\left(\frac{\beta}{2^*}\right)^{\frac{\beta}{2}},
\]
we deduce that
\[
\xi_1^{\frac{\alpha}{2}}\xi_2^{\frac{\beta}{2}}
\le
\left(\frac{\alpha}{2^*}\right)^{\frac{\alpha}{2}}
\left(\frac{\beta}{2^*}\right)^{\frac{\beta}{2}}
(\xi_1+\xi_2)^{\frac{N}{N-2}}.
\]

Assume by contradiction that $\xi_1+\xi_2>0$. Then, for $\varepsilon>0$ small enough, we get

\[
\xi_1+\xi_2
\ge
S^{N/2}
\left[
2^*\nu\,2^{\frac{2}{N-2}}
\left(\frac{\alpha}{2^*}\right)^{\frac{\alpha}{2}}
\left(\frac{\beta}{2^*}\right)^{\frac{\beta}{2}}
\right]^{-\frac{N-2}{2}},
\]
and 
\[
c
\ge
\frac{S^{N/2}}{N}
\left[
2^*\nu\,2^{\frac{2}{N-2}}
\left(\frac{\alpha}{2^*}\right)^{\frac{\alpha}{2}}
\left(\frac{\beta}{2^*}\right)^{\frac{\beta}{2}}
\right]^{-\frac{N-2}{2}},
\]
contradicting the assumption.

\textbf{Case 3}: $q=\alpha+\beta=2^*$.

Reasoning as in the previous cases, we get
\begin{equation}\label{conditions errors 3}
\|(\theta_n,\sigma_n)\|^2
=
\int_\Omega\left(|\theta_n|^{2^*}+|\sigma_n|^{2^*}\right)
+
2^*\nu\int_\Omega|\theta_n|^{\alpha}|\sigma_n|^{\beta}
+o(1),
\end{equation}
and
\begin{equation}\label{energy estimate 3}
\begin{aligned}
c+o(1)=J_\nu(u_n,v_n)&=
\frac12\|(u_n,v_n)\|^2
-\frac{1}{2^*}\int_\Omega\left(|u_n|^{2^*}+|v_n|^{2^*}\right)
-\nu\int_\Omega|u_n|^\alpha|v_n|^\beta\\
&\ge
\left(\frac12-\frac{1}{2^*}\right)\|(\theta_n,\sigma_n)\|^2
+o(1)=
\frac{\xi_1+\xi_2}{N}+o(1),
\end{aligned}
\end{equation}
as $n\to+\infty$.

On the other hand, by \eqref{conditions errors 3} and Cherrier's inequality,
Lemma \ref{Cherrier}, for every $\varepsilon>0$ we get
\begin{align*}
|\nabla\theta_n|_2^2+|\nabla\sigma_n|_2^2
&=
\int_\Omega\left(|\theta_n|^{2^*}+|\sigma_n|^{2^*}\right)
+
2^*\nu\int_\Omega|\theta_n|^\alpha|\sigma_n|^\beta
+o(1)\\
&\le
|\theta_n|_{2^*}^{2^*}
+
|\sigma_n|_{2^*}^{2^*}
+
2^*\nu |\theta_n|_{2^*}^{\alpha}
|\sigma_n|_{2^*}^{\beta}
+o(1)\\
&\le
\left(\frac{2^{2/N}}{S}+\varepsilon\right)^{\frac{2^*}{2}}
|\nabla\theta_n|_2^{2^*}
+
\left(\frac{2^{2/N}}{S}+\varepsilon\right)^{\frac{2^*}{2}}
|\nabla\sigma_n|_2^{2^*}\\
&\quad
+
2^*\nu
\left(\frac{2^{2/N}}{S}+\varepsilon\right)^{\frac{\alpha}{2}}
|\nabla\theta_n|_2^\alpha
\left(\frac{2^{2/N}}{S}+\varepsilon\right)^{\frac{\beta}{2}}
|\nabla\sigma_n|_2^\beta
+o(1)\\
&=
\left(\frac{2^{2/N}}{S}+\varepsilon\right)^{\frac{N}{N-2}}
\left[
|\nabla\theta_n|_2^{2^*}
+
|\nabla\sigma_n|_2^{2^*}
+
2^*\nu|\nabla\theta_n|_2^\alpha
|\nabla\sigma_n|_2^\beta
\right]
+o(1).
\end{align*}
Passing to the limit as $n\to+\infty$, we obtain
\[
\xi_1+\xi_2
\le
\left(\frac{2^{2/N}}{S}+\varepsilon\right)^{\frac{N}{N-2}}
\left[
\xi_1^{\frac{N}{N-2}}
+
\xi_2^{\frac{N}{N-2}}
+
2^*\nu\xi_1^{\frac{\alpha}{2}}\xi_2^{\frac{\beta}{2}}
\right].
\]

Now we estimate the term in brackets. Recall
\[
M_{\alpha,\beta,\nu}
=
\max_{s\in[0,1]}
\left[
s^{\frac{N}{N-2}}
+
(1-s)^{\frac{N}{N-2}}
+
2^*\nu s^{\frac{\alpha}{2}}(1-s)^{\frac{\beta}{2}}
\right].
\]
Therefore,
\[
\xi_1^{\frac{N}{N-2}}
+
\xi_2^{\frac{N}{N-2}}
+
2^*\nu\xi_1^{\frac{\alpha}{2}}\xi_2^{\frac{\beta}{2}}
\le
M_{\alpha,\beta,\nu}
(\xi_1+\xi_2)^{\frac{N}{N-2}}.
\]
Hence
\[
\xi_1+\xi_2
\le
\left(\frac{2^{2/N}}{S}+\varepsilon\right)^{\frac{N}{N-2}}
M_{\alpha,\beta,\nu}
(\xi_1+\xi_2)^{\frac{N}{N-2}}.
\]

Assume by contradiction that $\xi_1+\xi_2>0$. Then, for $\varepsilon>0$ small enough, we get
\[
\xi_1+\xi_2
\ge
S^{N/2}
\left[
2^{\frac{2}{N-2}}M_{\alpha,\beta,\nu}
\right]^{-\frac{N-2}{2}}.
\]
Hence, by \eqref{energy estimate 3},
\[
c
\ge
\frac{S^{N/2}}{N}
\left[
2^{\frac{2}{N-2}}M_{\alpha,\beta,\nu}
\right]^{-\frac{N-2}{2}},
\]
contradicting the assumption.

\end{proof}

{It remains to show that the ground-state minimization level lies below these thresholds. To this end, we use the strict Sobolev bound for the auxiliary scalar critical problem.}

\begin{proposition}\label{prop:cnu-below-critical-level}
Assume that 
\[
\text{either $q<\alpha+\beta=2^*$ or $q=\alpha+\beta=2^*$.}
\]
 One has that\begin{equation}
c_\nu
<
\begin{cases}
\displaystyle
\frac{S^{N/2}}{N}
\left[
2^*\nu\,2^{\frac{2}{N-2}}
\left(\frac{\alpha}{2^*}\right)^{\alpha/2}
\left(\frac{\beta}{2^*}\right)^{\beta/2}
\right]^{-\frac{N-2}{2}}
&\text{if $q<2^*$ and $\alpha+\beta=2^*$,}\\[1.2em]
\displaystyle
\frac{S^{N/2}}{N}
\left[
2^{\frac{2}{N-2}}M_{\alpha,\beta,\nu}
\right]^{-\frac{N-2}{2}}
&\text{if $\alpha+\beta=q=2^*$,}
\end{cases}
\end{equation}
 where \[
M_{\alpha,\beta,\nu}
:=
\max_{s\in[0,1]}
\left[
s^{\frac{N}{N-2}}
+
(1-s)^{\frac{N}{N-2}}
+
2^*\nu s^{\alpha/2}(1-s)^{\beta/2}
\right].
\] 
\end{proposition}

\begin{proof}
Set $p:=2^*$ and $\bar\lambda:=\max\{\lambda_1,\lambda_2\}$.
By Theorem~\ref{existence semi-trivial}, applied to the
auxiliary scalar problem with exponent $p=2^*$ and
parameter $\bar\lambda$, there exists $w\in H^1(\Omega)$
such that
\[
|w|_p=1,\qquad
\|w\|_{\bar\lambda}^2<\frac{S}{2^{2/N}}.
\]
For $a,b\geq0$ with $a^2+b^2=1$, set
\[
A:=a^2\|w\|_{\lambda_1}^2+b^2\|w\|_{\lambda_2}^2
\leq \|w\|_{\bar\lambda}^2
<\frac{S}{2^{2/N}}.
\]
By Proposition~\ref{projection nehari}, neglecting
the nonpositive pure-power terms when $q<p$, we obtain
\[
c_\nu
\leq\max_{t>0}J_\nu(taw,tbw)
\leq\max_{t>0}
\left\{\frac{A}{2}t^2-\frac{D}{p}t^p\right\},
\]
where
\[
D:=
\begin{cases}
p\nu a^\alpha b^\beta,
&\text{if }q<p,\\
a^p+b^p+p\nu a^\alpha b^\beta,
&\text{if }q=p.
\end{cases}
\]
We take $a,b>0$ when $q<p$, so that $D>0$ in both
cases. Since $p=2N/(N-2)$, maximizing in $t$ yields
\[
c_\nu
\leq\frac{1}{N}A^{N/2}D^{-\frac{N-2}{2}}
<\frac{S^{N/2}}{2N}D^{-\frac{N-2}{2}}.
\]

If $q<\alpha+\beta=p$, choose
$a=\sqrt{\alpha/p}$ and $b=\sqrt{\beta/p}$. Then
\[
D=p\nu
\left(\frac{\alpha}{p}\right)^{\alpha/2}
\left(\frac{\beta}{p}\right)^{\beta/2},
\]
and the first inequality follows.

If $q=\alpha+\beta=p$, let $s_0\in[0,1]$ be a
maximizer in the definition of $M_{\alpha,\beta,\nu}$.
Choosing $a=\sqrt{s_0}$ and $b=\sqrt{1-s_0}$, we have
$D=M_{\alpha,\beta,\nu}$, which gives the second
inequality.
\end{proof}

{For critical pure growth, scalar competitors give an additional strict estimate.}

\begin{remark}\label{bound c_nu semi-trivial}
Since the ground state solutions $w_{\lambda_1}$ and $w_{\lambda_2}$ of
\eqref{scalar eq}, corresponding respectively to $\lambda=\lambda_1$ and
$\lambda=\lambda_2$, satisfy
\[
(w_{\lambda_1},0),(0,w_{\lambda_2})\in\mathcal N_\nu,
\]
we have
\[
c_\nu\le \min\left\{L_{\lambda_1},L_{\lambda_2}\right\}.
\]
Moreover, by Theorem~\ref{existence semi-trivial}, the semi-trivial levels satisfy
\[
L_{\lambda_i}<\frac{S^{N/2}}{2N},\qquad q=2^*,\quad i=1,2.
\]
Therefore,
\begin{equation}\label{stima semi-trivial}
c_\nu\le\min\left\{L_{\lambda_1},L_{\lambda_2}\right\}
<\frac{S^{N/2}}{2N},\qquad q=2^*.
\end{equation}
\end{remark}

{We can now combine the minimizing sequence, compactness and the strict energy bounds to prove the first main theorem.}

\begin{proof}[{Proof of Theorem~\ref{thm:ground-state-attained}}]
By Proposition~\ref{prop:ps-sequence-cnu}, there exists a bounded Palais-Smale
sequence \(\{(u_n,v_n)\}\subset\mathcal N_\nu\) for \(J_\nu\) at level \(c_\nu\).
In the subcritical case, Theorem~\ref{thm:compactness-ps} gives compactness at every
level. In the critical cases, the strict estimates in
Proposition~\ref{prop:cnu-below-critical-level} and Remark~\ref{bound c_nu semi-trivial}
place \(c_\nu\) below the corresponding compactness threshold in
Theorem~\ref{thm:compactness-ps}. Hence, up to a subsequence,
\((u_n,v_n)\to(u_\nu,v_\nu)\) strongly in \(H\). Therefore
\[
J_\nu'(u_\nu,v_\nu)=0,
\qquad
J_\nu(u_\nu,v_\nu)=c_\nu.
\]
Since \(c_\nu>0\), we have \((u_\nu,v_\nu)\ne(0,0)\). Thus \((u_\nu,v_\nu)\) is an
admissible competitor in the definition of \(g_\nu\), and so \(g_\nu\le c_\nu\).
Conversely, every nontrivial critical point of \(J_\nu\) belongs to
\(\mathcal N_\nu\); hence, by the definition of \(c_\nu\), one has
\(c_\nu\le J_\nu(u,v)\) for every admissible competitor in the definition of
\(g_\nu\). Taking the infimum gives \(c_\nu\le g_\nu\). Consequently
\(g_\nu=c_\nu\), and the critical point \((u_\nu,v_\nu)\) attains \(g_\nu\).

{Since both the energy functional and the Nehari manifold are invariant under taking componentwise absolute values, a nonnegative minimizing sequence may be chosen from the outset. In particular, \((|u_\nu|,|v_\nu|)\) is also a minimizer and hence, since the Nehari manifold is a natural constraint, a nonnegative weak solution. By the strong maximum principle, each of its nontrivial components is strictly positive in \(\Omega\).}
\end{proof}

{Once existence is established, the next task is to determine when the minimizer lies on a coordinate axis.}

\begin{proof}[{Proof of Theorem~\ref{thm:intro-ground-classification}}]
By the semi-trivial competitors, for every \(\nu>0\) one has
\[
c_\nu=g_\nu\le L.
\]

We first prove (\ref{case:gs-semitrivial}). We give the details when
\(\lambda_1<\lambda_2\) and \(\beta\ge2\); the case
\(\lambda_2<\lambda_1\) and \(\alpha\ge2\) is symmetric. Since the scalar level
\(L_\lambda\) is {strictly} increasing with respect to \(\lambda\), we have
\[
L=L_{\lambda_1}<L_{\lambda_2}.
\]
{

Arguing by contradiction, assume that there exist \(\nu_n\to0^+\) and fully nontrivial critical points \((u_n,v_n)\) of \(J_{\nu_n}\) such that
\[
J_{\nu_n}(u_n,v_n)=g_{\nu_n}=c_{\nu_n}\le L_{\lambda_1}.
\]
}
 
 Moreover, the coercive lower bound on
\(\mathcal N_{\nu_n}\) gives
\[
J_{\nu_n}(u_n,v_n)
\ge
\kappa_0\|(u_n,v_n)\|^2,
\]
so \(\{(u_n,v_n)\}\) is bounded in \(H\).

We claim that the second component cannot vanish. Indeed, from the second equation
of \eqref{eq:general-neumann-system}, Hölder's inequality and the Sobolev
embedding yield
\[
\|v_n\|_{\lambda_2}^2
=
|v_n|_q^q+
\nu_n\beta\int_\Omega |u_n|^\alpha |v_n|^\beta
\le
C\|v_n\|_{\lambda_2}^q
+C\nu_n\|u_n\|_{\lambda_1}^\alpha\|v_n\|_{\lambda_2}^\beta.
\]
If \(\|v_n\|_{\lambda_2}\to0\), dividing by \(\|v_n\|_{\lambda_2}^2\) gives
\[
1\le C\|v_n\|_{\lambda_2}^{q-2}
+C\nu_n\|u_n\|_{\lambda_1}^\alpha\|v_n\|_{\lambda_2}^{\beta-2}=o(1),
\]
because \(q>2\), \(\beta\ge2\), \(\nu_n\to0\), and \(\{u_n\}\) is bounded. This
is impossible. Hence \(\|v_n\|_{\lambda_2}\) is bounded away from zero.

Since \(\nu_n\to0\) and \(\{(u_n,v_n)\}\) is bounded, we have
\[
\nu_n\int_\Omega |u_n|^\alpha |v_n|^\beta=o(1).
\]
{By boundedness and $\nu_n\to0$, we also have $J_0'(u_n,v_n)=o(1)$ in $H'$. Hence, up to a subsequence, $\{(u_n,v_n)\}$ is a Palais--Smale sequence for the decoupled functional $J_0(u,v)=\mathcal I_{\lambda_1}(u)+\mathcal I_{\lambda_2}(v)$ at some level $c\le L$. Since $L<S^{N/2}/(2N)$ when $q=2^*$, the compactness argument in Theorem~\ref{thm:compactness-ps}, applied to $J_0$ (with only the pure-power nonlinearities), yields}
\[
(u_n,v_n)\to(u_0,v_0)\qquad\text{strongly in }H.
\]
The lower bound on \(\|v_n\|_{\lambda_2}\) implies \(v_0\not\equiv0\). Passing to
the limit in the weak formulation, the coupling terms disappear and we obtain
\[
\mathcal I_{\lambda_1}'(u_0)=0,
\qquad
\mathcal I_{\lambda_2}'(v_0)=0.
\]
Therefore
\[
\mathcal I_{\lambda_2}(v_0)\ge L_{\lambda_2},
\]
and, if \(u_0\not\equiv0\), also \(\mathcal I_{\lambda_1}(u_0)\ge L_{\lambda_1}\).
Therefore
\[
L_{\lambda_1}
\ge
\lim_{n\to\infty}J_{\nu_n}(u_n,v_n)
\ge
L_{\lambda_2},
\]
which is a contradiction. Hence every ground state is semi-trivial for all sufficiently small
$\nu>0$. Since the semi-trivial competitors give
$c_\nu\le L_{\lambda_1}$, while every nontrivial semi-trivial critical
point has energy at least $L_{\lambda_1}$, we obtain
\[
c_\nu=g_\nu=L_{\lambda_1}.
\]

Finally, a ground state cannot be of the form $(0,v)$, since in that
case
\[
L_{\lambda_1}
=c_\nu
=\mathcal I_{\lambda_2}(v)
\ge L_{\lambda_2}
>L_{\lambda_1}.
\]
Thus every ground state is of the form $(w_{\lambda_1},0)$, where $w_{\lambda_1}$ is a least
energy solution of~\eqref{scalar eq} with $\lambda=\lambda_1$.

{If $\lambda_1=\lambda_2=\lambda$ and $\alpha,\beta\ge2$, we can repeat previous arguments to prove that
$\|u_n\|_{\lambda},\|v_n\|_{\lambda}\ge\delta>0$, hence $u_0,v_0\not\equiv0$ and
\[
\lim_{n\to\infty}J_{\nu_n}(u_n,v_n)=\mathcal I_{\lambda}(u_0)+\mathcal I_{\lambda}(v_0)\ge 2 L_{\lambda}>L\ge c_{\nu_n},
\]
a contradiction. Thus every ground state is semi-trivial, $c_\nu=g_\nu=L$, and it is of the form $(w_\lambda,0)$ or $(0,w_\lambda)$.}

\

We now prove (\ref{case:gs-nontrivial}). If the lower-energy semi-trivial ground state
is a saddle point as in alternative (\ref{case:saddle}) of Theorem~\ref{thm:semi-trivial-nature},
then there exist fully nontrivial points of \(\mathcal N_\nu\) with energy strictly
below the corresponding semi-trivial level \(L\). Hence \(c_\nu<L\). Since every
nonzero semi-trivial critical point has energy at least \(L\), a ground state at
level \(g_\nu=c_\nu\) is fully nontrivial. Therefore it belongs to the class
which defines \(\ell_\nu\), and, since always \(g_\nu\le\ell_\nu\), we get
\[
c_\nu=g_\nu=\ell_\nu<L.
\]

We now prove (\ref{case:gs-large}). Let \(z\in H^1(\Omega)\),
\(z\not\equiv0\), and recall that \(\alpha+\beta>2\). By
Proposition~\ref{projection nehari},
\[
c_\nu\le \max_{t>0}J_\nu(tz,tz).
\]
If
\[
A_z:=\|z\|_{\lambda_1}^2+\|z\|_{\lambda_2}^2,
\qquad
B_z:=\int_\Omega |z|^{\alpha+\beta}>0,
\]
then, neglecting the negative pure-power terms, we obtain
\[
J_\nu(tz,tz)
\le
\frac{A_z}{2}t^2-\nu B_z t^{\alpha+\beta}.
\]
Therefore
\[
\max_{t>0}J_\nu(tz,tz)
\le
\max_{t>0}\left(\frac{A_z}{2}t^2-\nu B_z t^{\alpha+\beta}\right)
=
\frac{\alpha+\beta-2}{2(\alpha+\beta)}A_z
\left(
\frac{A_z}{(\alpha+\beta)\nu B_z}
\right)^{\frac{2}{\alpha+\beta-2}},
\]
and the right-hand side tends to zero as \(\nu\to+\infty\). Hence
\(c_\nu\to0\) as \(\nu\to+\infty\). Since \(L>0\), there exists \(\nu^*>0\) such
that
\[
c_\nu<L,
\qquad\forall\,\nu\ge\nu^*.
\]
For such \(\nu\), a ground state cannot be semi-trivial, because every nonzero
semi-trivial critical point has energy at least \(L\). Thus every ground state is
fully nontrivial. Since \(g_\nu=c_\nu\) by Theorem~\ref{thm:ground-state-attained}
and the ground state itself belongs to the class defining \(\ell_\nu\), we obtain
\[
g_\nu=c_\nu=\ell_\nu<L,
\qquad\forall\,\nu\ge\nu^*.
\]
{Finally, by Theorem~\ref{thm:ground-state-attained}, every nontrivial component of a ground state has constant sign and is strictly positive up to a change of sign. In particular, in cases (\ref{case:gs-nontrivial}) and (\ref{case:gs-large}), both components can be chosen strictly positive.}
\end{proof}

\begingroup
\begin{remark}\label{rem:ground-state-threshold}
The previous theorem can be interpreted in terms of a global
coupling threshold. Indeed, by the radial characterization of
$\mathcal N_\nu$, the map $ \nu\longmapsto c_\nu$
is nonincreasing. Since $c_\nu\le L$ for every $\nu>0$, where
$L$ is defined in {Theorem~\ref{thm:intro-ground-classification}}, we may define
\[
\nu_\sharp
:=
\inf\{\nu>0:\ c_\nu<L\}.
\]
Then
\[
c_\nu=L
\qquad\text{for }0<\nu<\nu_\sharp,
\]
whereas
\[
c_\nu<L
\qquad\text{for }\nu>\nu_\sharp.
\]
In the latter range every ground state is fully nontrivial and,
therefore,
\[
g_\nu=c_\nu=\ell_\nu<L.
\]

Under the assumptions of
{Theorem~\ref{thm:intro-ground-classification}}(\ref{case:gs-semitrivial}) one has
$\nu_\sharp>0$, while under those of part~(\ref{case:gs-nontrivial}) one has
$\nu_\sharp=0$. Moreover,
{Theorem~\ref{thm:intro-ground-classification}}(\ref{case:gs-large}) implies
$\nu_\sharp<+\infty$.

Notice also that $c_\nu$ is strictly decreasing once it falls below
$L$. Indeed, if $c_{\nu_1}<L$ and $\nu_2>\nu_1$, a ground state
$(u_{\nu_1},v_{\nu_1})$ is fully nontrivial, and hence
\[
\max_{t>0}J_{\nu_2}(tu_{\nu_1},tv_{\nu_1})
<
\max_{t>0}J_{\nu_1}(tu_{\nu_1},tv_{\nu_1})
=
c_{\nu_1}.
\]
Therefore $c_{\nu_2}<c_{\nu_1}$.
\end{remark}
\endgroup

\begingroup
\begin{remark}\label{rem:large-coupling-rate}
The argument in the proof of
{Theorem~\ref{thm:intro-ground-classification}}(\ref{case:gs-large}) also gives the
precise order of decay of the ground state level as
$\nu\to+\infty$. More precisely,
\[
c_\nu
\asymp
\nu^{-\frac{2}{\alpha+\beta-2}}.
\]
Since $c_\nu=g_\nu=\ell_\nu$ for $\nu$ sufficiently large, the same
estimate holds for the ground state and least energy levels.

Indeed, fixing $z\in H^1(\Omega)\setminus\{0\}$, the same test used
in the proof of {Theorem~\ref{thm:intro-ground-classification}}(\ref{case:gs-large})
gives
\[
c_\nu
\le
\max_{t>0}
\left\{
\frac{t^2}{2}
\bigl(\|z\|_{\lambda_1}^2+\|z\|_{\lambda_2}^2\bigr)
-
\nu t^{\alpha+\beta}\int_\Omega |z|^{\alpha+\beta}
\right\}
\le
C\nu^{-\frac{2}{\alpha+\beta-2}}.
\]
Let $(u_\nu,v_\nu)$ be a ground state. By~\eqref{coercivity},
\[
\kappa_0\|(u_\nu,v_\nu)\|^2
\le
c_\nu,
\]
and hence
\[
\|(u_\nu,v_\nu)\|
\le
C\nu^{-\frac1{\alpha+\beta-2}}
\longrightarrow0.
\]
Using the Nehari identity and the Sobolev embeddings, we obtain
\[
\|(u_\nu,v_\nu)\|^2
\le
C\|(u_\nu,v_\nu)\|^q
+
C\nu\|(u_\nu,v_\nu)\|^{\alpha+\beta}.
\]
Since $q>2$ and $\|(u_\nu,v_\nu)\|\to0$, the first term can be
absorbed for $\nu$ sufficiently large. Therefore
\[
\|(u_\nu,v_\nu)\|
\ge
c\nu^{-\frac1{\alpha+\beta-2}},
\]
and~\eqref{coercivity} yields
\[
c_\nu
\ge
c\nu^{-\frac{2}{\alpha+\beta-2}}.
\]
In particular, every family of ground states satisfies
\[
\|(u_\nu,v_\nu)\|
\asymp
\nu^{-\frac1{\alpha+\beta-2}}
\qquad\text{as }\nu\to+\infty.
\]
\end{remark}
\endgroup

{We now turn to the exclusion of constant ground states, using either an energy comparison or a direction of descent on the Nehari manifold.}

\begin{proof}[{Proof of Proposition~\ref{prop:nonconstant-general-condition}}]
By Remark \ref{bound c_nu semi-trivial}, using the semi-trivial competitors, we have
\[
g_\nu=c_\nu\le \min\{L_{\lambda_1},L_{\lambda_2}\}.
\]
Moreover, by Lemma \ref{stima L_lambda} together with
Theorem \ref{existence semi-trivial}, there exists a constant \(C>0\) such that
\[
L_{\lambda_i}
\le
C\lambda_i^{\frac{q}{q-2}-\frac N2},
\qquad i=1,2.
\]
Hence
\[
g_\nu
\le \min\{L_{\lambda_1},L_{\lambda_2}\}
\le
C\min\left\{
\lambda_1^{\frac{q}{q-2}-\frac N2},
\lambda_2^{\frac{q}{q-2}-\frac N2}
\right\}.
\]

Assume by contradiction that the ground state solution \((u,v)\) is constant.
{Since the system and its energy are invariant under independent
sign changes of the components, we may assume that $(u,v)=(k_1,k_2)$,
where $k_1,k_2\ge0$ and $k_1+k_2>0$; either component may vanish.}
In particular,
\[
g_\nu=J_\nu(k_1,k_2).
\]

Since \((k_1,k_2)\) is a constant solution, it satisfies
\[
\lambda_1 k_1^2=k_1^q+\nu\alpha k_1^\alpha k_2^\beta,
\qquad
\lambda_2 k_2^2=k_2^q+\nu\beta k_1^\alpha k_2^\beta.
\]
Therefore
\begin{equation}\label{eq:constant-spectral-identity}
\lambda_1 k_1^2+\lambda_2 k_2^2
=
k_1^q+k_2^q+\nu(\alpha+\beta)k_1^\alpha k_2^\beta.
\end{equation}
Moreover, using the expression of \(J_\nu\) on constant functions, we have
\[
\begin{aligned}
J_\nu(k_1,k_2)
&=
|\Omega|
\left[
\frac12(\lambda_1 k_1^2+\lambda_2 k_2^2)
-\frac1q(k_1^q+k_2^q)
-\nu k_1^\alpha k_2^\beta
\right] \\
&=
|\Omega|
\left[
\left(\frac12-\frac1q\right)(k_1^q+k_2^q)
+
\nu\left(\frac{\alpha+\beta}{2}-1\right)k_1^\alpha k_2^\beta
\right].
\end{aligned}
\]
Hence
\[
J_\nu(k_1,k_2)
\ge
|\Omega|
\min\left\{
\frac{q-2}{2q},
\frac{\alpha+\beta-2}{2(\alpha+\beta)}
\right\}
\left(
k_1^q+k_2^q+\nu(\alpha+\beta)k_1^\alpha k_2^\beta
\right),
\]
and therefore
\[
J_\nu(k_1,k_2)
\ge
|\Omega|
\min\left\{
\frac{q-2}{2q},
\frac{\alpha+\beta-2}{2(\alpha+\beta)}
\right\}
\left(
\lambda_1 k_1^2+\lambda_2 k_2^2
\right).
\]

{If alternative~(\ref{alt:constant-energy}) holds for $(k_1,k_2)$, we obtain}
\[
C\min\left\{
\lambda_1^{\frac{q}{q-2}-\frac N2},
\lambda_2^{\frac{q}{q-2}-\frac N2}
\right\}
<
|\Omega|
\min\left\{
\frac{q-2}{2q},
\frac{\alpha+\beta-2}{2(\alpha+\beta)}
\right\}
\left(
\lambda_1 k_1^2+\lambda_2 k_2^2
\right)
\le J_\nu(k_1,k_2).
\]
Combining this with the previous upper bound for \(c_\nu\), we get
\[
g_\nu
\le
C\min\left\{
\lambda_1^{\frac{q}{q-2}-\frac N2},
\lambda_2^{\frac{q}{q-2}-\frac N2}
\right\}
<
J_\nu(k_1,k_2)
=
g_\nu,
\]
which is impossible.

\begingroup
If instead alternative~(\ref{alt:constant-spectral}) holds, set $k=(k_1,k_2)$.
Let \(\phi\) be a normalized Neumann eigenfunction associated with
\(\mu_1(\Omega)\), namely
\[
\int_\Omega\phi=0,\qquad
\int_\Omega\phi^2=1,\qquad
\int_\Omega|\nabla\phi|^2=\mu_1(\Omega).
\]

For \(s\) close to zero, set
\[
z_s=\bigl(k_1(1+s\phi),k_2(1+s\phi)\bigr),
\qquad F(t,s)=J_\nu(tz_s).
\]
Since \(\phi\) is bounded, \(1+s\phi>0\) for all sufficiently
small \(|s|\). Thus \(F\) is smooth near \((1,0)\), including
when one component of \(k\) vanishes. By
\eqref{eq:constant-spectral-identity},
\[
F_t(1,0)=0,\qquad
F_{tt}(1,0)
=-|\Omega|\bigl[(q-2)(k_1^q+k_2^q)+\nu (\alpha+\beta)(\alpha+\beta-2)k_1^\alpha k_2^\beta \bigr]<0.
\]
The implicit function theorem yields a smooth function \(t(s)>0\)
such that \(t(0)=1\) and \(F_t(t(s),s)=0\). In particular,
\(t(s)z_s\in\mathcal N_\nu\).

Since \(k\) is constant, every term in \(F_s(t,0)\) is proportional
to \(\int_\Omega\phi\). Hence \(F_s(t,0)=0\) for \(t\) near one,
and therefore \(F_{ts}(1,0)=0\). Differentiating
\(F_t(t(s),s)=0\) at \(s=0\) gives \(t'(0)=0\). It follows that
the energy along the projected curve has vanishing first derivative
at zero and second derivative
\[
\begin{aligned}
\left.\frac{d^2}{ds^2}J_\nu(t(s)z_s)\right|_{s=0}
&=F_{ss}(1,0)\\
&=\mu_1(\Omega)(k_1^2+k_2^2)
  +\lambda_1k_1^2+\lambda_2k_2^2\\
&\quad -(q-1)(k_1^q+k_2^q)-\nu (\alpha+\beta)(\alpha+\beta-1)k_1^\alpha k_2^\beta\\
&=\mu_1(\Omega)(k_1^2+k_2^2)
  -(q-2)(k_1^q+k_2^q)\\
&\quad-\nu (\alpha+\beta)(\alpha+\beta-2)k_1^\alpha k_2^\beta,
\end{aligned}
\]
where the last equality follows from
\eqref{eq:constant-spectral-identity}. By alternative~(\ref{alt:constant-spectral}), this derivative is negative.
Consequently, \(J_\nu(t(s)z_s)<J_\nu(k)\) for all sufficiently
small \(s\ne0\). Since \(t(s)z_s\in\mathcal N_\nu\), we obtain
\[
g_\nu=c_\nu\le J_\nu(t(s)z_s)<J_\nu(k)=g_\nu,
\]
which is again a contradiction.
\par\endgroup

{Therefore no nonzero constant solution, including a semi-trivial
one, can attain the ground-state level $g_\nu$. Consequently, $(u,v)$ is
nonconstant.}
\end{proof}

\begingroup

\begin{proof}[Proof of Corollary~\ref{cor:intro-nonconstant}]
\begingroup
Fix $\nu>0$ and let $(k_1,k_2)$ be any nonzero nonnegative constant solution.
 Set $d=\min\{q-2,\alpha+\beta-2\}$. By the identities \eqref{eq:kk} in Proposition~\ref{prop:nonconstant-general-condition}
we obtain
\begin{equation}\label{eq:kkd}
    \begin{aligned}
&(q-2)(k_1^q+k_2^q)
+\nu(\alpha+\beta)(\alpha+\beta-2)k_1^\alpha k_2^\beta\\
&\qquad\geq d(\lambda_1k_1^2+\lambda_2k_2^2)
\geq d\min\{\lambda_1,\lambda_2\}(k_1^2+k_2^2).
\end{aligned}
\end{equation}

By the hypothesis of the corollary,
\[
(q-2)(k_1^q+k_2^q)
+\nu(\alpha+\beta)(\alpha+\beta-2)k_1^\alpha k_2^\beta >\mu_1(\Omega)(k_1^2+k_2^2).
\]
Thus alternative~(\ref{alt:constant-spectral}) of Proposition~\ref{prop:nonconstant-general-condition}
holds for every such constant solution. The conclusion follows from that proposition,
for every $\nu>0$.
\par\endgroup
\end{proof}
\endgroup

\begin{remark}
{The hypothesis of Proposition~\ref{prop:nonconstant-general-condition}
includes the semi-trivial constant solutions. This is necessary in order to
exclude all constant ground states, not only fully nontrivial ones.}

The energy comparison and the spectral criterion can be applied
separately to each constant solution. Indeed, setting
\(L=\min\{L_{\lambda_1},L_{\lambda_2}\}\), we have \(g_\nu\leq L\)
by comparison with the semi-trivial states. Thus every ground state
is nonconstant provided that each nonzero nonnegative constant
solution \(k\) satisfies either \(J_\nu(k)>L\) or
alternative~(\ref{alt:constant-spectral}) of Proposition~\ref{prop:nonconstant-general-condition}. The latter condition can exclude
a constant solution even when \(J_\nu(k)\leq L\).

For a semi-trivial constant solution \(k=(k_1,0)\), condition
(\ref{alt:constant-spectral}) reduces to
\(\mu_1(\Omega)<(q-2)\lambda_1\), since
\(k_1^{q-2}=\lambda_1\). The analogous condition for \(k=(0,k_2)\)
involves only \(\lambda_2\).
\end{remark}

\begin{remark}\label{remark:explicit-homogeneous-condition}
Assume that \(\alpha+\beta=q\), and set
\(
\lambda_*:=\min\{\lambda_1,\lambda_2\}.
\)
{The energy alternative in Proposition~\ref{prop:nonconstant-general-condition} admits a sufficient condition depending only on the parameters.}
{Indeed, if $(k_1,k_2)$ is a nonzero nonnegative constant
solution, including a semi-trivial one, then}
\[
\lambda_1k_1^2+\lambda_2k_2^2
=k_1^q+k_2^q+\nu q k_1^\alpha k_2^\beta.
\]
By the weighted Young inequality,
\[
k_1^q+k_2^q\le(k_1^2+k_2^2)^{q/2},
\qquad
k_1^\alpha k_2^\beta
\le
\left(\frac{\alpha}{q}\right)^{\alpha/2}
\left(\frac{\beta}{q}\right)^{\beta/2}
(k_1^2+k_2^2)^{q/2}.
\]
Therefore,
\[
\lambda_*(k_1^2+k_2^2)
\le
\left[
1+\nu q
\left(\frac{\alpha}{q}\right)^{\alpha/2}
\left(\frac{\beta}{q}\right)^{\beta/2}
\right](k_1^2+k_2^2)^{q/2},
\]
which yields
\[
\lambda_1k_1^2+\lambda_2k_2^2
\ge
\lambda_*^{\frac q{q-2}}
\left[
1+\nu q
\left(\frac{\alpha}{q}\right)^{\alpha/2}
\left(\frac{\beta}{q}\right)^{\beta/2}
\right]^{-\frac{2}{q-2}}.
\]
Moreover, in the homogeneous case the energy of a constant solution satisfies
the exact identity
\[
J_\nu(k_1,k_2)
=
|\Omega|\frac{q-2}{2q}
\bigl(\lambda_1k_1^2+\lambda_2k_2^2\bigr).
\]
It follows that the explicit condition
\begin{equation}\label{explicit homogeneous nonconstant condition}
C\min_{i=1,2}
\lambda_i^{\frac q{q-2}-\frac N2}
<
|\Omega|\frac{q-2}{2q}
\lambda_*^{\frac q{q-2}}
\left[
1+\nu q
\left(\frac{\alpha}{q}\right)^{\alpha/2}
\left(\frac{\beta}{q}\right)^{\beta/2}
\right]^{-\frac{2}{q-2}}
\end{equation}
{is sufficient to exclude every nonzero constant solution from
the ground-state level.}
\end{remark}

\section{Least energy solutions in the weakly cooperative case}\label{sec:least-energy}

{In contrast to the ground-state problem, minimization among fully nontrivial states must keep track of both components. We use two constraints and treat separately the regimes with both interaction exponents at least two and with asymmetric exponents.}

\subsection{An approach via a two-constraint Nehari set}\label{subsec:two-constraint}

Throughout this subsection, we assume that \(\alpha,\beta\ge2\).

Define
\begin{equation}\label{def two constraint nehari}
\mathcal M_\nu
:=
\left\{
(u,v)\in H:\ u\not\equiv0,\ v\not\equiv0,\quad
\left\langle J_\nu'(u,v),(u,0)\right\rangle=0,\quad
\left\langle J_\nu'(u,v),(0,v)\right\rangle=0
\right\}.
\end{equation}
Equivalently, \((u,v)\in\mathcal M_\nu\) if and only if both components are
nonzero and
\begin{align}
\|u\|_{\lambda_1}^2
&=\int_\Omega |u|^q
+\nu\alpha\int_\Omega |u|^\alpha|v|^\beta,
\label{two nehari first identity}\\
\|v\|_{\lambda_2}^2
&=\int_\Omega |v|^q
+\nu\beta\int_\Omega |u|^\alpha|v|^\beta.
\label{two nehari second identity}
\end{align}
Adding \eqref{two nehari first identity} and
\eqref{two nehari second identity}, we obtain
\(
\left\langle J_\nu'(u,v),(u,v)\right\rangle=0,
\)
and therefore
\(
\mathcal M_\nu\subset\mathcal N_\nu.
\)
Consequently, by Lemma~\ref{nehari manifold 1} and the coercive estimate
\eqref{coercivity}, \(J_\nu\) is positive and coercive on
\(\mathcal M_\nu\).
We then introduce the minimization level
\begin{equation}\label{def two constraint level}
m_\nu:=\inf_{(u,v)\in\mathcal M_\nu}J_\nu(u,v).
\end{equation}

{The first issue is whether one of the components can vanish along a bounded family as the coupling tends to zero.}

\begin{lemma}\label{two constraint uniform component bounds}
Let \(\nu_n\to0^+\) and let
\(\{(u_n,v_n)\}\subset H\) be such that
\[
(u_n,v_n)\in\mathcal M_{\nu_n}
\qquad\text{and}\qquad
\sup_n\|(u_n,v_n)\|<+\infty.
\]
Then there exists \(\delta>0\) such that
\begin{equation}\label{two constraint component lower bounds}
\|u_n\|_{\lambda_1}\ge\delta,
\qquad
\|v_n\|_{\lambda_2}\ge\delta
\qquad\text{for every }n\in\mathbb N.
\end{equation}
\end{lemma}
\begin{proof}
By \eqref{two nehari first identity}, H\"older's inequality and the Sobolev
embeddings,
\[
\|u_n\|_{\lambda_1}^2
\le C\|u_n\|_{\lambda_1}^q
+C\nu_n\|u_n\|_{\lambda_1}^\alpha
\|v_n\|_{\lambda_2}^\beta.
\]
Assume by contradiction that, along a subsequence,
\(\|u_n\|_{\lambda_1}\to0\). Since \(u_n\not\equiv0\), dividing by
\(\|u_n\|_{\lambda_1}^2\) gives
\[
1\le C\|u_n\|_{\lambda_1}^{q-2}
+C\nu_n\|u_n\|_{\lambda_1}^{\alpha-2}
\|v_n\|_{\lambda_2}^\beta=o(1),
\]
where we used \(q>2\), \(\alpha\ge2\), \(\nu_n\to0\), and the boundedness
of \(\{v_n\}\). This is impossible. Hence the first lower bound in
\eqref{two constraint component lower bounds} holds. Similarly,
\eqref{two nehari second identity} gives
\[
1\le C\|v_n\|_{\lambda_2}^{q-2}
+C\nu_n\|u_n\|_{\lambda_1}^{\alpha}
\|v_n\|_{\lambda_2}^{\beta-2},
\]
and the same argument proves the second lower bound.
\end{proof}

Every fully nontrivial critical point of \(J_\nu\) belongs to
\(\mathcal M_\nu\); consequently,
\begin{equation}\label{two constraint level below les}
m_\nu\le\ell_\nu.
\end{equation}
The converse inequality follows once one proves that \(m_\nu\) is attained at
a free critical point of \(J_\nu\).

Let
\[
G_{\nu,1}(u,v):=\left\langle J_\nu'(u,v),(u,0)\right\rangle,
\qquad
G_{\nu,2}(u,v):=\left\langle J_\nu'(u,v),(0,v)\right\rangle.
\]
Thus \(\mathcal M_\nu\) is the zero set of
\(G_\nu=(G_{\nu,1},G_{\nu,2})\), with the coordinate axes removed. The
derivative of the two constraints in the directions \((u,0)\) and
\((0,v)\), at a point of \(\mathcal M_\nu\), is represented by the symmetric
matrix
\[
\mathcal A_\nu(u,v)
=
\begin{bmatrix}
\left\langle G_{\nu,1}'(u,v),(u,0)\right\rangle
&
\left\langle G_{\nu,1}'(u,v),(0,v)\right\rangle
\\[2mm]
\left\langle G_{\nu,2}'(u,v),(u,0)\right\rangle
&
\left\langle G_{\nu,2}'(u,v),(0,v)\right\rangle
\end{bmatrix}
\]
A direct computation gives
\begin{equation}\label{two constraint jacobian matrix}
\mathcal A_\nu(u,v)
=
\begin{bmatrix}
(2-q)\displaystyle\int_\Omega|u|^q
+\nu\alpha(2-\alpha)\displaystyle\int_\Omega|u|^\alpha|v|^\beta
&
-\nu\alpha\beta\displaystyle\int_\Omega|u|^\alpha|v|^\beta
\\[3mm]
-\nu\alpha\beta\displaystyle\int_\Omega|u|^\alpha|v|^\beta
&
(2-q)\displaystyle\int_\Omega|v|^q
+\nu\beta(2-\beta)\displaystyle\int_\Omega|u|^\alpha|v|^\beta
\end{bmatrix}.
\end{equation}
{The lower bounds just obtained allow us to control the Jacobian of the two constraints.}

\begin{lemma}\label{two constraint manifold lemma}
For every \(R>0\), there exist
\(\nu_R>0\) and \(c_R>0\) such that
\begin{equation}\label{two constraint matrix invertibility}
\det\mathcal A_\nu(u,v)\ge c_R>0
\end{equation}
for every \(\nu\in(0,\nu_R)\) and every
\((u,v)\in\mathcal M_\nu\) satisfying \(\|(u,v)\|\le R\). Consequently,
\(\mathcal M_\nu\) is locally a \(C^1\) submanifold of \(H\) of codimension
two at every such point.
\end{lemma}
\begin{proof}
We first claim that there exist \(\delta_R>0\) and, after possibly decreasing
\(\nu_R\),
\begin{equation}\label{two constraint uniform bounds on ball}
\|u\|_{\lambda_1}\ge\delta_R,
\qquad
\|v\|_{\lambda_2}\ge\delta_R
\end{equation}
for every \(\nu\in(0,\nu_R)\) and every
\((u,v)\in\mathcal M_\nu\) with \(\|(u,v)\|\le R\). Otherwise, there would
exist \(\nu_n\to0^+\) and
\((u_n,v_n)\in\mathcal M_{\nu_n}\), bounded by \(R\), such that one of the
two component norms tends to zero. This contradicts Lemma
\ref{two constraint uniform component bounds}.

By H\"older's inequality and the Sobolev embeddings, there exists
\(C_R>0\) such that
\begin{equation}\label{two constraint interaction upper bound}
\int_\Omega |u|^\alpha|v|^\beta\le C_R
\end{equation}
whenever \(\|(u,v)\|\le R\). The first Nehari identity and
\eqref{two constraint uniform bounds on ball} give
\[
\int_\Omega|u|^q
=\|u\|_{\lambda_1}^2
-\nu\alpha\int_\Omega|u|^\alpha|v|^\beta
\ge\delta_R^2-\nu\alpha C_R.
\]
The second identity gives analogously
\[
\int_\Omega|v|^q
\ge\delta_R^2-\nu\beta C_R.
\]
Decreasing \(\nu_R\) once more, we obtain
\begin{equation}\label{two constraint Lq lower bounds}
\int_\Omega|u|^q\ge\frac{\delta_R^2}{2},
\qquad
\int_\Omega|v|^q\ge\frac{\delta_R^2}{2}.
\end{equation}

A direct expansion of the determinant in
\eqref{two constraint jacobian matrix} yields
\begin{align*}
\det\mathcal A_\nu(u,v)
={}&(q-2)^2
\left(\int_\Omega|u|^q\right)
\left(\int_\Omega|v|^q\right)\\
&+\nu(q-2)\beta(\beta-2)
\left(\int_\Omega|u|^q\right)
\left(\int_\Omega|u|^\alpha|v|^\beta\right)\\
&+\nu(q-2)\alpha(\alpha-2)
\left(\int_\Omega|v|^q\right)
\left(\int_\Omega|u|^\alpha|v|^\beta\right)\\
&-2\nu^2\alpha\beta(\alpha+\beta-2)
\left(\int_\Omega|u|^\alpha|v|^\beta\right)^2.
\end{align*}
Therefore, by \eqref{two constraint interaction upper bound} and
\eqref{two constraint Lq lower bounds},
\[
\det\mathcal A_\nu(u,v)
\ge
\frac{(q-2)^2\delta_R^4}{4}
-2\nu^2\alpha\beta(\alpha+\beta-2)C_R^2.
\]
Choosing \(\nu_R>0\) sufficiently small, the right-hand side is bounded from
below by a positive constant \(c_R\), proving
\eqref{two constraint matrix invertibility}.

Finally, consider
\[
G_\nu=(G_{\nu,1},G_{\nu,2}):
\bigl(H^1(\Omega)\setminus\{0\}\bigr)^2\to\mathbb R^2.
\]
The matrix \(\mathcal A_\nu(u,v)\) is the matrix of the restriction of
\(G_\nu'(u,v)\) to the space spanned by \((u,0)\) and \((0,v)\).
Since this matrix is invertible, \(G_\nu'(u,v)\) is surjective. The implicit
function theorem then shows that
\(G_\nu^{-1}(0)=\mathcal M_\nu\) is locally a \(C^1\) submanifold of
codimension two.
\end{proof}

{To locate the minimizing level, we next perturb a pair of positive scalar ground states.}

\begin{lemma}\label{two constraint upper bound lemma}
There exists \(\nu_1>0\) such that, for every
\(\nu\in(0,\nu_1)\), one has
\begin{equation}\label{two constraint strict upper bound}
m_\nu {<}  L_{\lambda_1}+L_{\lambda_2}. 
\end{equation}
\end{lemma}
\begin{proof}
Let \(w_{\lambda_i}\) be a positive least energy solution of the scalar
problem with parameter \(\lambda_i\), \(i=1,2\). Set
\begin{align*}
F_1(t,s,\nu)
&:=t^2\|w_{\lambda_1}\|_{\lambda_1}^2
-t^q\int_\Omega|w_{\lambda_1}|^q
-\nu\alpha t^\alpha s^\beta
\int_\Omega|w_{\lambda_1}|^\alpha|w_{\lambda_2}|^\beta,\\
F_2(t,s,\nu)
&:=s^2\|w_{\lambda_2}\|_{\lambda_2}^2
-s^q\int_\Omega|w_{\lambda_2}|^q
-\nu\beta t^\alpha s^\beta
\int_\Omega|w_{\lambda_1}|^\alpha|w_{\lambda_2}|^\beta.
\end{align*}
Since
\[
\|w_{\lambda_i}\|_{\lambda_i}^2
=\int_\Omega|w_{\lambda_i}|^q,
\qquad i=1,2,
\]
we have \(F_1(1,1,0)=F_2(1,1,0)=0\). Moreover, the Jacobian matrix with
respect to \((t,s)\), evaluated at \((1,1,0)\), is
\[
\begin{bmatrix}
(2-q)\|w_{\lambda_1}\|_{\lambda_1}^2 & 0\\
0 & (2-q)\|w_{\lambda_2}\|_{\lambda_2}^2
\end{bmatrix},
\]
which is invertible because \(q>2\). Therefore, by the implicit function
theorem, there exist \(\nu_1>0\) and positive functions
\(t_\nu,s_\nu\), defined for \(\nu\in(0,\nu_1)\), such that
\[
F_1(t_\nu,s_\nu,\nu)=F_2(t_\nu,s_\nu,\nu)=0.
\]
Equivalently,
\[
(t_\nu w_{\lambda_1},s_\nu w_{\lambda_2})\in\mathcal M_\nu.
\]
For \(i=1,2\), the  map
\[
r\mapsto
\frac{r^2}{2}\|w_{\lambda_i}\|_{\lambda_i}^2
-\frac{r^q}{q}\int_\Omega|w_{\lambda_i}|^q
\]
attains its maximum at \(r=1\), and its maximum value is
\(L_{\lambda_i}\). Consequently,
\begin{align*}
m_\nu
&\le J_\nu(t_\nu w_{\lambda_1},s_\nu w_{\lambda_2})\\
&=
\left(
\frac{t_\nu^2}{2}\|w_{\lambda_1}\|_{\lambda_1}^2
-\frac{t_\nu^q}{q}\int_\Omega|w_{\lambda_1}|^q
\right)
+\left(
\frac{s_\nu^2}{2}\|w_{\lambda_2}\|_{\lambda_2}^2
-\frac{s_\nu^q}{q}\int_\Omega|w_{\lambda_2}|^q
\right)\\
&\qquad
{-\nu t_\nu^\alpha s_\nu^\beta
\int_\Omega
w_{\lambda_1}^\alpha w_{\lambda_2}^\beta}\\
&<
L_{\lambda_1}+L_{\lambda_2}.
\end{align*}
Since the coupling term does not vanish, \eqref{two constraint strict upper bound} is satisfied.
\end{proof}

{The strict upper bound and the regularity of the constraint now yield a minimizing Palais--Smale sequence.}

\begin{lemma}\label{two constraint minimizing ps sequence}
There exist \(\nu_0>0\) and \(R>0\) such that, for every
\(\nu\in(0,\nu_0)\), there exists a minimizing sequence
\(\{(u_n,v_n)\}\subset\mathcal M_\nu\) for \(m_\nu\) satisfying
\begin{equation}\label{two constraint uniform minimizing bound}
\|(u_n,v_n)\|\le R
\qquad\text{for every }n,
\end{equation}
and
\begin{equation}\label{two constraint free ps}
J_\nu'(u_n,v_n)\to0
\qquad\text{in }H'.
\end{equation}
In particular, the bound \(R\) can be chosen independently of
\(\nu\in(0,\nu_0)\).
\end{lemma}
\begin{proof}
Fix
\[
K>L_{\lambda_1}+L_{\lambda_2}.
\]
By \eqref{two constraint strict upper bound}, after decreasing \(\nu_0\), we
have \(m_\nu<K\) for every \(\nu\in(0,\nu_0)\). The coercive estimate
\eqref{coercivity} gives
\[
J_\nu(u,v)\ge\kappa_0\|(u,v)\|^2
\qquad\text{on }\mathcal M_\nu,
\]
where \(\kappa_0>0\) is independent of \(\nu\). Hence  the uniform bound \eqref{two constraint uniform minimizing bound} holds.

Since, by \eqref{two constraint uniform bounds on ball}, the sublevel set
\[
\{(u,v)\in\mathcal{M}_\nu:\ J_\nu(u,v)\le K\}
\] is closed in $H$ and hence complete, Ekeland's Variational Principle applies and we may assume that there exist \(a_n,b_n\in\mathbb R\)
such that
\begin{equation}\label{two constraint lagrange multipliers}
J_\nu'(u_n,v_n)
-a_nG_{\nu,1}'(u_n,v_n)
-b_nG_{\nu,2}'(u_n,v_n)
\to0
\qquad\text{in }H'.
\end{equation}
Testing \eqref{two constraint lagrange multipliers} with \((u_n,0)\) and
\((0,v_n)\) yields
\[
\mathcal A_\nu(u_n,v_n)
\binom{a_n}{b_n}=o(1).
\]
The uniform estimate \eqref{two constraint matrix invertibility} implies
\(a_n,b_n\to0\). Moreover, the sequences
\[
\{G_{\nu,1}'(u_n,v_n)\},
\qquad
\{G_{\nu,2}'(u_n,v_n)\}
\]
are bounded in \(H'\), because
\(\{(u_n,v_n)\}\) is bounded in \(H\). Passing to the limit in
\eqref{two constraint lagrange multipliers} proves
\eqref{two constraint free ps}.
\end{proof}

\begingroup
{We are ready to prove attainment; in the critical cases it is essential to rule out the loss of either component separately.}

\begin{proposition}\label{two constraint attainment}
For \(\nu>0\) sufficiently small, \(m_\nu\) is attained by a fully
nontrivial critical point of \(J_\nu\). In particular, \(m_\nu=\ell_\nu\).
{A least energy solution can be chosen with both
components strictly positive in $\Omega$.}
\end{proposition}
\endgroup
\begin{proof}
Let \(\{(u_n,v_n)\}\) be the sequence given by
Lemma~\ref{two constraint minimizing ps sequence}, which is a bounded
Palais--Smale sequence for \(J_\nu\) at level \(m_\nu\).

Therefore, up to a subsequence,
there exists \((u,v)\in H\) such that
\[
u_n\rightharpoonup u,
\qquad
v_n\rightharpoonup v
\quad\text{in }H^1(\Omega),
\]
and, if \(N\ge3\),
\[
u_n\rightharpoonup u,
\qquad
v_n\rightharpoonup v
\quad\text{in }L^{2^*}(\Omega).
\]
Moreover,
\[
u_n\to u,
\qquad
v_n\to v
\quad\text{strongly in }L^p(\Omega),
\qquad 1\le p<2^*,
\]
and a.e. in \(\Omega\).
Passing to the limit in the weak formulation, as in the
proof of Theorem~\ref{thm:compactness-ps}, we obtain
$J_\nu'(u,v)=0$.

In the subcritical case
\(2<q,\alpha+\beta<2^*\), the same argument used in
Theorem~\ref{thm:compactness-ps} gives
\[
o(1)=\left\langle J_\nu'(u_n,v_n)-J_\nu'(u,v),(u_n-u,v_n-v)\right\rangle
=\|(u_n-u,v_n-v)\|^2+o(1),
\]
so \((u_n,v_n)\to(u,v)\) strongly in \(H\).
For \(\nu>0\) sufficiently small, \eqref{two constraint uniform bounds on ball}
then gives \(u,v\not\equiv0\). By continuity of \(J_\nu\) and \(J_\nu'\),
we have \(J_\nu(u,v)=m_\nu\) and \(J_\nu'(u,v)=0\).
Together with \eqref{two constraint level below les}, this proves
\(m_\nu=\ell_\nu\) in the subcritical case.

It remains to consider the critical cases. Set
\[
\theta_n:=u_n-u,
\qquad
\sigma_n:=v_n-v.
\]
By the Brezis--Lieb lemma \cite{brezis1983relation}, if \(q=2^*\), then
\eqref{BL-q} and \eqref{BL-q-v} hold. Similarly, when \(\alpha+\beta=2^*\),
Lemma~\ref{BL-interaction term} gives \eqref{BL-mixed}.
Passing to a further subsequence, we may assume that the following limits are
finite:
\[
\xi_1:=\lim_{n\to+\infty}\int_\Omega |\nabla\theta_n|^2,
\qquad
\xi_2:=\lim_{n\to+\infty}\int_\Omega |\nabla\sigma_n|^2.
\]

\smallskip
\noindent\emph{Step 1: both weak limits are nonzero.}
The identity \(J_\nu'(u,v)=0\) implies that
either \((u,v)=(0,0)\) or \((u,v)\in\mathcal N_\nu\), so
\eqref{coercivity} yields \(J_\nu(u,v)\ge0\) in either case.
Since \(\theta_n,\sigma_n\to0\)
in \(L^2(\Omega)\), \eqref{two constraint uniform minimizing bound} and
\eqref{two constraint uniform bounds on ball} give
\[
\xi_1+\xi_2\le R^2,\qquad
u=0\ \Longrightarrow\ \xi_1\ge\delta_R^2,\qquad
v=0\ \Longrightarrow\ \xi_2\ge\delta_R^2.
\]

\textbf{Case 1:} \(q=2^*\) and \(\alpha+\beta<2^*\).
By compactness in \(L^{\alpha+\beta}(\Omega)\),
\[
\lim_{n\to+\infty}\int_\Omega
|\theta_n|^\alpha|\sigma_n|^\beta=0.
\]
Testing \(J_\nu'(u_n,v_n)=o(1)\)  with \((u_n,0)\) and
\((0,v_n)\), and \(J_\nu'(u,v)=0\) with \((u,0)\) and \((0,v)\),
we subtract the corresponding identities and argue as in
\eqref{condition errors}. Using \eqref{BL-q} and \eqref{BL-q-v},
we obtain
\begin{equation}\label{two constraint case1 xi identities}
\xi_1=\lim_{n\to+\infty}\int_\Omega|\theta_n|^{2^*},\qquad
\xi_2=\lim_{n\to+\infty}\int_\Omega|\sigma_n|^{2^*}.
\end{equation}
By Cherrier's inequality, for every \(\varepsilon>0\),
\begin{equation}\label{two constraint cherrier estimates}
\begin{aligned}
\lim_{n\to+\infty}\int_\Omega|\theta_n|^{2^*}
&\le\left(\frac{2^{2/N}}{S}+\varepsilon\right)^{\frac{N}{N-2}}
\xi_1^{\frac{N}{N-2}},\\
\lim_{n\to+\infty}\int_\Omega|\sigma_n|^{2^*}
&\le\left(\frac{2^{2/N}}{S}+\varepsilon\right)^{\frac{N}{N-2}}
\xi_2^{\frac{N}{N-2}}.
\end{aligned}
\end{equation}
These estimates hold in all three critical cases, since the
\(L^2\) remainders tend to zero.
Consequently, in the present case, letting \(\varepsilon\to0^+\) gives
\begin{equation}\label{two constraint case1 xi bound}
\xi_i>0\quad\Longrightarrow\quad\xi_i\ge\frac{S^{N/2}}2,
\qquad i=1,2.
\end{equation}
If \(u=v=0\), then \(\xi_1,\xi_2>0\), and
\eqref{stima c} gives
\[
m_\nu\ge\frac{\xi_1+\xi_2}{N}
\ge\frac{S^{N/2}}{N}>L_{\lambda_1}+L_{\lambda_2},
\]
contrary to \eqref{two constraint strict upper bound}.
If \(u\not\equiv0\) and \(v=0\), then \(u\) is a nontrivial scalar
solution, hence \(J_\nu(u,0)\ge L_{\lambda_1}\), while \(\xi_2>0\).
Arguing as in \eqref{stima c}, retaining \(J_\nu(u,0)\), and using
\eqref{two constraint case1 xi bound},
\[
m_\nu\ge L_{\lambda_1}+\frac{S^{N/2}}{2N}
>L_{\lambda_1}+L_{\lambda_2},
\]
again a contradiction. Here we used Theorem~\ref{existence semi-trivial}.
The case \(u=0\), \(v\not\equiv0\) is symmetric. Thus \(u,v\not\equiv0\).

\textbf{Case 2:} \(q<2^*\) and \(\alpha+\beta=2^*\).
By compactness in \(L^q(\Omega)\),
\[
\int_\Omega|\theta_n|^q=o(1),\qquad
\int_\Omega|\sigma_n|^q=o(1).
\]
Arguing as in \eqref{condition errors2}, using \eqref{BL-mixed}, we obtain
\[
\xi_1+\xi_2=2^*\nu\lim_{n\to+\infty}
\int_\Omega|\theta_n|^\alpha|\sigma_n|^\beta.
\]
By H\"older's inequality and \eqref{two constraint cherrier estimates},
letting \(\varepsilon\to0^+\),
\begin{align*}
\xi_1+\xi_2
&\le2^*\nu\left(\frac{2^{2/N}}{S}\right)^{\frac{N}{N-2}}
\xi_1^{\alpha/2}\xi_2^{\beta/2}\\
&\le2^*\nu\left(\frac{2^{2/N}}{S}\right)^{\frac{N}{N-2}}
\left(\frac{\alpha}{2^*}\right)^{\alpha/2}
\left(\frac{\beta}{2^*}\right)^{\beta/2}
(\xi_1+\xi_2)^{\frac{N}{N-2}}.
\end{align*}
Consequently, either \(\xi_1+\xi_2=0\), or
\begin{equation}\label{two constraint case2 xi bound}
\xi_1+\xi_2\ge S^{N/2}
\left[2^*\nu\,2^{\frac{2}{N-2}}
\left(\frac{\alpha}{2^*}\right)^{\alpha/2}
\left(\frac{\beta}{2^*}\right)^{\beta/2}\right]^{-\frac{N-2}{2}}.
\end{equation}
The lower bound in \eqref{two constraint case2 xi bound} tends to infinity as
\(\nu\to0^+\), whereas \(\xi_1+\xi_2\le R^2\), uniformly in \(\nu\).
Thus \(\xi_1=\xi_2=0\) for \(\nu>0\) small, and neither weak limit vanishes.

\textbf{Case 3:} \(q=\alpha+\beta=2^*\).
Repeating the componentwise testing and subtraction of Case 1,
and using \eqref{BL-q}--\eqref{BL-mixed}, we obtain
\begin{equation}\label{two constraint case3 defect identities}
\begin{aligned}
\xi_1&=\lim_{n\to+\infty}\left(\int_\Omega|\theta_n|^{2^*}
+\nu\alpha\int_\Omega|\theta_n|^\alpha|\sigma_n|^\beta\right),\\
\xi_2&=\lim_{n\to+\infty}\left(\int_\Omega|\sigma_n|^{2^*}
+\nu\beta\int_\Omega|\theta_n|^\alpha|\sigma_n|^\beta\right).
\end{aligned}
\end{equation}
H\"older's inequality
and \eqref{two constraint cherrier estimates}, letting \(\varepsilon\to0^+\), give
\[
\lim_{n\to+\infty}\int_\Omega|\theta_n|^\alpha|\sigma_n|^\beta
\le\left(\frac{2^{2/N}}{S}\right)^{\frac{N}{N-2}}
\xi_1^{\alpha/2}\xi_2^{\beta/2}.
\]
Since \(\alpha,\beta\ge2\) and \(\xi_i\le R^2\),
there is \(C_R>0\), independent of \(\nu\), such that
\[
\alpha\lim_{n\to+\infty}\int_\Omega|\theta_n|^\alpha|\sigma_n|^\beta
\le C_R\xi_1,\qquad
\beta\lim_{n\to+\infty}\int_\Omega|\theta_n|^\alpha|\sigma_n|^\beta
\le C_R\xi_2.
\]
Combining \eqref{two constraint case3 defect identities} with
\eqref{two constraint cherrier estimates}, for \(\nu C_R<1\) we obtain
\[
\xi_i>0\quad\Longrightarrow\quad
\xi_i\ge\frac{S^{N/2}}2(1-\nu C_R)^{(N-2)/2},\qquad i=1,2.
\]
By Theorem~\ref{existence semi-trivial}, we may decrease \(\nu\) so that
\[
\frac{S^{N/2}}{N}(1-\nu C_R)^{(N-2)/2}
>L_{\lambda_1}+L_{\lambda_2}.
\]
If \(\xi_1,\xi_2>0\), arguing as in \eqref{stima c}, now with
\(q=\alpha+\beta=2^*\), and using \(J_\nu(u,v)\ge0\), we obtain
\[
m_\nu\ge J_\nu(u,v)+\frac{\xi_1+\xi_2}{N}
\ge\frac{\xi_1+\xi_2}{N}
\ge\frac{S^{N/2}}{N}(1-\nu C_R)^{(N-2)/2}
>L_{\lambda_1}+L_{\lambda_2},
\]
contrary to \eqref{two constraint strict upper bound}.
Thus \(\xi_1\) and \(\xi_2\) cannot both be positive.
In particular, \(u=v=0\) is impossible.

Suppose that \(u\not\equiv0\) and \(v=0\). Then \(u\) is a nontrivial
scalar solution, hence \(J_\nu(u,0)\ge L_{\lambda_1}\), and \(\xi_2>0\).
The preceding argument forces \(\xi_1=0\), so the mixed remainder
vanishes. By \eqref{two constraint case3 defect identities},
\(\xi_2=\lim_{n\to+\infty}\int_\Omega|\sigma_n|^{2^*}\), and the argument
of \eqref{two constraint case1 xi bound} yields \(\xi_2\ge S^{N/2}/2\).
Consequently, arguing as in \eqref{stima c} and retaining \(J_\nu(u,0)\),
\[
m_\nu\ge L_{\lambda_1}+\frac{S^{N/2}}{2N}
>L_{\lambda_1}+L_{\lambda_2},
\]
contrary to \eqref{two constraint strict upper bound}.
The case \(u=0\), \(v\not\equiv0\) is symmetric. Thus both weak limits
are nonzero.

\smallskip
\noindent\emph{Step 2: strong convergence.}
Since \(J_\nu'(u,v)=0\) and \(u,v\not\equiv0\), we have
\((u,v)\in\mathcal M_\nu\), hence \(J_\nu(u,v)\ge m_\nu\).

\textbf{Case 1:} \(q=2^*\) and \(\alpha+\beta<2^*\).
Arguing as in \eqref{stima c}, retaining \(J_\nu(u,v)\), and using
\eqref{two constraint case1 xi identities},
\[
0\ge m_\nu-J_\nu(u,v)\ge\frac{\xi_1+\xi_2}{N}\ge0,
\]
so \(\xi_1=\xi_2=0\).

\textbf{Case 2:} \(q<2^*\) and \(\alpha+\beta=2^*\).
As already shown in Step 1 using \eqref{two constraint case2 xi bound} and the
uniform bound \(\xi_1+\xi_2\le R^2\), we have \(\xi_1=\xi_2=0\).

\textbf{Case 3:} \(q=\alpha+\beta=2^*\).
Arguing as in \eqref{stima c}, now with \(q=\alpha+\beta=2^*\),
retaining \(J_\nu(u,v)\), and using \eqref{two constraint case3 defect identities}, we obtain
\begin{align*}
0&\ge m_\nu-J_\nu(u,v)\ge\frac{\xi_1+\xi_2}{N}\\
&=\frac1N\lim_{n\to+\infty}\int_\Omega
\left(|\theta_n|^{2^*}+|\sigma_n|^{2^*}
+2^*\nu|\theta_n|^\alpha|\sigma_n|^\beta\right)\ge0.
\end{align*}
Thus \(\xi_1=\xi_2=0\) also in this case.

In all cases, \((u_n,v_n)\to(u,v)\) strongly in \(H\), and
\(J_\nu(u,v)=m_\nu\). Finally,
\eqref{two constraint level below les} and the definition of \(\ell_\nu\)
imply \(m_\nu=\ell_\nu\).
{Since both \(J_\nu\) and \(\mathcal M_\nu\) are invariant under taking componentwise absolute values, \((|u|,|v|)\) is also a minimizer on \(\mathcal M_\nu\). Moreover,  \((|u|,|v|)\) is a free critical point of \(J_\nu\), hence a nonnegative weak solution of \eqref{eq:general-neumann-system}. Since both components are nontrivial, the strong maximum principle yields \(|u|,|v|>0\) in \(\Omega\).}
\end{proof}

\subsection{The two-constraint Nehari set in the asymmetric regime}
\label{asym:subsection}

We now complement the construction of Subsection~\ref{subsec:two-constraint}
by treating the regime
\begin{equation}\label{asym:assumptions}
\lambda_1<\lambda_2,\qquad 1<\alpha<2,\qquad \beta\ge2.
\end{equation}

\subsubsection{Definition and basic estimates}

{In the asymmetric regime only the second component has the uniform lower bound used in the preceding subsection.}

\begin{lemma}\label{asym:v-lower-bound}
For every \(R>0\), there exist \(\nu_R,\delta_R>0\) such that
\[
\|v\|_{\lambda_2}\ge\delta_R
\quad\text{if}\quad
(u,v)\in\mathcal M_\nu,\quad \|(u,v)\|\le R,
\quad 0<\nu<\nu_R.
\]
In particular, every bounded sequence
\((u_n,v_n)\in\mathcal M_{\nu_n}\), with \(\nu_n\to0^+\),
satisfies \(\inf_n\|v_n\|_{\lambda_2}>0\).
\end{lemma}
\begin{proof}
By H\"older's inequality and the Sobolev embeddings,
\[
\int_\Omega|u|^\alpha|v|^\beta
\le C\|u\|_{\lambda_1}^\alpha\|v\|_{\lambda_2}^\beta.
\]
Divide \eqref{two nehari second identity} by \(\|v\|_{\lambda_2}^2>0\).
On the ball of radius \(R\), this gives
\[
1\le C\|v\|_{\lambda_2}^{q-2}
+C\nu\|u\|_{\lambda_1}^{\alpha}\|v\|_{\lambda_2}^{\beta-2}
\le C\|v\|_{\lambda_2}^{q-2}+C\nu R^{\alpha+\beta-2}\le  C\|v\|_{\lambda_2}^{q-2}+\frac12,
\]
provided that \(\nu_R>0\) is chosen sufficiently small.
This proves the uniform bound. 
\end{proof}

On every fixed ball, \(\int_\Omega|u|^\alpha|v|^\beta\le C_R\). By decreasing \(\nu_R\),
Lemma~\ref{asym:v-lower-bound} therefore also gives
\begin{equation}\label{asym:B2-bound}
\int_\Omega|v|^q=\|v\|_{\lambda_2}^2-\nu\beta \int_\Omega|u|^\alpha|v|^\beta\ge\delta_R^2/2.
\end{equation}

{If the first component also stays away from zero, the energy remains close to or above the sum of the two scalar levels.}

\begin{lemma}\label{asym:large-u}
Fix \(R,r>0\). For all sufficiently small \(\nu>0\),
\[
J_\nu(u,v)\ge L_{\lambda_1}+L_{\lambda_2}-C_{R,r}\nu
\]
whenever \((u,v)\in\mathcal M_\nu\), \(\|(u,v)\|\le R\),
and \(\|u\|_{\lambda_1}\ge r\).
\end{lemma}
\begin{proof}
Here \(\|u\|_{\lambda_1}^2\ge r^2\), \(\|v\|_{\lambda_2}^2\ge\delta_R^2\), and
\[
    \|u\|_{\lambda_1}^2-\int_\Omega|u|^q=\nu\alpha \int_\Omega|u|^\alpha|v|^\beta, \quad \|v\|_{\lambda_2}^2-\int_\Omega|v|^q=\nu\beta \int_\Omega|u|^\alpha|v|^\beta.
\]
Thus \(\int_\Omega|u|^q\ge r^2/2\) and \(\int_\Omega|v|^q\ge\delta_R^2/2\) for small \(\nu\).
The scalar projections
\[
t_1:=\left(\frac{\|u\|_{\lambda_1}^2}{\int_\Omega|u|^q}\right)^{1/(q-2)},\qquad
t_2:=\left(\frac{\|v\|_{\lambda_2}^2}{\int_\Omega|v|^q}\right)^{1/(q-2)}
\]
satisfy \(t_i=1+O(\nu)\), uniformly on this set, and
\(t_1u\in N_{\lambda_1}\),
\(t_2v\in N_{\lambda_2}\). Since the squared norms \(\|u\|_{\lambda_1}^2,\|v\|_{\lambda_2}^2\) and the integrals
\(\int_\Omega|u|^q,\int_\Omega|v|^q,\int_\Omega|u|^\alpha|v|^\beta\) are bounded,
\[
J_\nu(u,v)
=\mathcal I_{\lambda_1}(t_1u)+\mathcal I_{\lambda_2}(t_2v)+O(\nu)
\ge L_{\lambda_1}+L_{\lambda_2}-C_{R,r}\nu.
\]
\end{proof}

\subsubsection{A strict upper bound}

{The preceding estimate suggests looking for test pairs near the opposite semi-trivial branch, with a small first component.}

\begin{proposition}\label{asym:strict-bound}
There exists \(\nu_0>0\) such that
\[
m_\nu<L_{\lambda_2}\qquad (0<\nu<\nu_0).
\]
More precisely, there exist
\((u_\nu,v_\nu)\in\mathcal M_\nu\) and a constant \(c_0>0\) such
that
\[
J_\nu(u_\nu,v_\nu)
=L_{\lambda_2}-c_0\nu^{2/(2-\alpha)}
+o\bigl(\nu^{2/(2-\alpha)}\bigr).
\]
\end{proposition}
\begin{proof}
Let \(w=w_{\lambda_2}>0\) be a scalar ground state given by
Theorem~\ref{existence semi-trivial}, and choose a smooth
nonnegative \(\varphi\not\equiv0\) such that
\[
\int_\Omega|\varphi|^\alpha w^\beta>0.
\]
Recall that \(\|w\|_{\lambda_2}^2=\int_\Omega w^q\), and set
\(\tau:=\nu^{1/(2-\alpha)}\). For the pair
\((\tau t\varphi,sw)\), the two constraints, after dividing the first
by \(\tau^2t^\alpha\), become
\begin{align*}
\|\varphi\|_{\lambda_1}^2 t^{2-\alpha}
-\tau^{q-2}\left(\int_\Omega|\varphi|^q\right) t^{q-\alpha}-\alpha s^\beta \left(\int_\Omega|\varphi|^\alpha w^\beta\right)&=0,\\
\|w\|_{\lambda_2}^2(s^2-s^q)-\beta\tau^2t^\alpha s^\beta \left(\int_\Omega|\varphi|^\alpha w^\beta\right)&=0.
\end{align*}
Regard \(a=\tau^{q-2}\) and \(b=\tau^2\) as independent parameters.
At \((a,b)=(0,0)\), a positive solution is
\[
t_0=\left(\frac{\alpha \left(\int_\Omega|\varphi|^\alpha w^\beta\right)}{\|\varphi\|_{\lambda_1}^2}\right)^{1/(2-\alpha)},
\qquad s_0=1.
\]
The Jacobian with respect to \((t,s)\) at this solution is
\[
\begin{bmatrix}
(2-\alpha)\|\varphi\|_{\lambda_1}^2 t_0^{1-\alpha}&-\alpha\beta \left(\int_\Omega|\varphi|^\alpha w^\beta\right)\\
0&(2-q)\|w\|_{\lambda_2}^2
\end{bmatrix},
\]
which is invertible. The implicit function theorem yields positive
\(t_\tau\to t_0\) and \(s_\tau\to1\) satisfying the constraints for
small \(\tau>0\). The second equation also gives
\(s_\tau-1=O(\tau^2)\). Thus $(u_\nu,v_\nu)$, with
\(u_\nu=\tau t_\tau\varphi\), \(v_\nu=s_\tau w\), has both components
nonzero and belongs to \(\mathcal M_\nu\). Moreover,
\begin{align*}
J_\nu(u_\nu,v_\nu)
&=L_{\lambda_2}
+\tau^2\left(\frac12 \|\varphi\|_{\lambda_1}^2 t_0^2-\left(\int_\Omega|\varphi|^\alpha w^\beta\right)t_0^\alpha\right)
+o(\tau^2)\\
&=L_{\lambda_2}
-\frac{2-\alpha}{2\alpha}\|\varphi\|_{\lambda_1}^2 t_0^2\tau^2+o(\tau^2).
\end{align*}
Here \(\mathcal I_{\lambda_2}(s_\tau w)=L_{\lambda_2}+O(\tau^4)\),
\(\tau^q=o(\tau^2)\), and
\(\|\varphi\|_{\lambda_1}^2 t_0^2=\alpha \left(\int_\Omega|\varphi|^\alpha w^\beta\right)t_0^\alpha\). This proves the claim.
\end{proof}

\subsubsection{The natural constraint below the scalar level}

{The strict upper bound identifies a region in which the two constraints remain regular despite the asymmetric exponents.}

\begin{lemma}\label{asym:regular-sublevel}
Assume \(1<\alpha<2\) and \(\beta\ge2\). For all sufficiently small
\(\nu>0\), and every fixed
\(K\in(m_\nu,L_{\lambda_2})\), the set
\[
X_{\nu,K}:=\{(u,v)\in\mathcal M_\nu:\ J_\nu(u,v)\le K\}
\]
is complete in the metric induced by \(H\). At every point of this set,
\(\mathcal M_\nu\) is locally a regular \(C^1\) submanifold of
codimension two and is a natural constraint.
\end{lemma}
\begin{proof}
By \eqref{coercivity}, all these sublevels lie in a fixed ball of
radius \(R\), independent of small \(\nu\) and of \(K<L_{\lambda_2}\).
Choose \(r>0\) sufficiently small that the Sobolev estimate
\(\int_\Omega|u|^q\le C\|u\|_{\lambda_1}^q\) implies
\begin{equation}\label{asym:small-u-diagonal}
(q-\alpha)\int_\Omega|u|^q\le\frac{2-\alpha}{2}\|u\|_{\lambda_1}^2
\quad\text{whenever }\|u\|_{\lambda_1}<r.
\end{equation}
Lemma~\ref{asym:large-u} shows, after decreasing \(\nu_0\), that every
point with \(J_\nu<L_{\lambda_2}\) in this ball has
\(0<\|u\|_{\lambda_1}<r\), since \(u\not\equiv0\) on \(\mathcal M_\nu\).

For fixed \(\nu,K\), we claim that
\(\|u\|_{\lambda_1}\ge\eta_{\nu,K}>0\) on \(X_{\nu,K}\).
Otherwise, take a sequence in this set with \(u_n\to0\) in
\(H^1(\Omega)\). The interaction tends to zero, whereas the second
component norm is bounded away from zero by
Lemma~\ref{asym:v-lower-bound}. Its scalar projection factor
\[
s_n:=\left(\frac{\|v_n\|_{\lambda_2}^2}
{\int_\Omega|v_n|^q}\right)^{1/(q-2)}
\]
therefore tends to one. As \(s_nv_n\in N_{\lambda_2}\),
\[
J_\nu(u_n,v_n)=\mathcal I_{\lambda_2}(s_nv_n)+o(1)
\ge L_{\lambda_2}+o(1),
\]
contradicting \(J_\nu(u_n,v_n)\le K<L_{\lambda_2}\).
The constraints and the energy are continuous, and the lower bounds
on both component norms prevent either component from vanishing under
strong limits. Hence
\(X_{\nu,K}\) is closed in \(H\), and therefore complete.

The maps \(G_{\nu,i}\) are \(C^1\) for \(\alpha,\beta>1\). Using
\eqref{two nehari first identity} in the matrix
\eqref{two constraint jacobian matrix}, whose algebraic expression
also holds in the present exponent range, we obtain
\begin{equation}\label{asym:matrix}
\begin{aligned}
(\mathcal A_\nu(u,v))_{11}
&=(2-\alpha)\|u\|_{\lambda_1}^2-(q-\alpha)\int_\Omega|u|^q,\\
(\mathcal A_\nu(u,v))_{12}=(\mathcal A_\nu(u,v))_{21}
&=-\nu\alpha\beta\int_\Omega|u|^\alpha|v|^\beta,\\
(\mathcal A_\nu(u,v))_{22}
&=-(q-2)\int_\Omega|v|^q-\nu\beta(\beta-2)\int_\Omega|u|^\alpha|v|^\beta.
\end{aligned}
\end{equation}
By \eqref{asym:small-u-diagonal} and \eqref{asym:B2-bound}, its diagonal
entries satisfy
\[
(\mathcal A_\nu)_{11}\ge\frac{2-\alpha}{2}\|u\|_{\lambda_1}^2>0,
\qquad
(\mathcal A_\nu)_{22}\le-\frac{q-2}{2}\delta_R^2<0.
\]
In particular,
\[
\det\mathcal A_\nu
\le-\frac{(2-\alpha)(q-2)}{4}\delta_R^2 \|u\|_{\lambda_1}^2
\le-\frac{(2-\alpha)(q-2)}{4}\delta_R^2\eta_{\nu,K}^2<0.
\]
The entries are bounded on the fixed ball, so the inverse is uniformly
bounded on \(X_{\nu,K}\). Surjectivity of the constraint derivative and
the implicit function theorem give the local manifold assertion.

If a point in this sublevel is constrained critical, write
\(J_\nu'=aG_{\nu,1}'+bG_{\nu,2}'\). Testing with the two component
directions gives \(\mathcal A_\nu(a,b)^T=0\), because
\(G_{\nu,1}=G_{\nu,2}=0\). Invertibility implies \(a=b=0\), which
proves the natural constraint assertion.
\end{proof}

{We may therefore apply Ekeland's principle on a suitable complete sublevel set.}

\begin{lemma}\label{asym:free-ps}
If \(1<\alpha<2\) and \(\beta\ge2\), then for each sufficiently small
fixed \(\nu>0\), there exists a minimizing sequence
\((u_n,v_n)\in\mathcal M_\nu\) such that
\[
J_\nu(u_n,v_n)\to m_\nu,\qquad
J_\nu'(u_n,v_n)\to0\ \text{in }H',\qquad
\|(u_n,v_n)\|\le R,
\]
where \(R\) can be chosen independently of small \(\nu\).
\end{lemma}
\begin{proof}
Proposition~\ref{asym:strict-bound} allows us to fix
\(K\in(m_\nu,L_{\lambda_2})\). Apply Ekeland's variational
principle \cite{ekeland1974variational} on the complete set
\(X_{\nu,K}\), obtaining a minimizing sequence \((u_n,v_n)\) with
\(J_\nu(u_n,v_n)\to m_\nu\). As in the proof
of Lemma~\ref{two constraint minimizing ps sequence}, there exist
\(a_n,b_n\in\mathbb R\) such that
\[
J_\nu'(u_n,v_n)-a_nG_{\nu,1}'(u_n,v_n)
-b_nG_{\nu,2}'(u_n,v_n)\to0\quad\text{in }H'.
\]
Testing with \((u_n,0)\) and \((0,v_n)\), and using the uniform inverse
bound from Lemma~\ref{asym:regular-sublevel}, gives \(a_n,b_n\to0\).
The derivatives \(G_{\nu,i}'\) are bounded on bounded subsets of \(H\),
by the Sobolev embeddings. Hence \(J_\nu'(u_n,v_n)\to0\) in \(H'\).
Finally, \eqref{coercivity} gives the bound \(R\).
\end{proof}

\subsubsection{Attainment in the range \(1<\alpha<2\)}

\begingroup
{The remaining step is to combine the free Palais--Smale sequence with the compactness thresholds established in Section~\ref{sec:ground-states}.}

\begin{proposition}\label{asym:attainment}
Assume \(1<\alpha<2\), \(\beta\ge2\), $\lambda_1<\lambda_2$, and the standing subcritical or
critical exponent assumptions. For all sufficiently small \(\nu>0\),
\(m_\nu\) is attained by a fully nontrivial critical point of
\(J_\nu\), and
\[
m_\nu=\ell_\nu<L_{\lambda_2}.
\]
{The minimizer can be chosen with both components
strictly positive.}
\end{proposition}
\endgroup
\begin{proof}
Take the bounded Palais--Smale sequence of Lemma~\ref{asym:free-ps}.
We apply Theorem~\ref{thm:compactness-ps} at level \(m_\nu\).
In the subcritical case \(q,\alpha+\beta<2^*\), its assertion~(\ref{case:ps-subcritical})
applies directly. In the critical cases, Proposition~\ref{asym:strict-bound}
gives \(m_\nu<L_{\lambda_2}\), and we check the thresholds in
Theorem~\ref{thm:compactness-ps}(\ref{case:ps-critical}).

\smallskip
\noindent\textbf{Case 1:} \(q=2^*\), \(\alpha+\beta<2^*\).
By Theorem~\ref{existence semi-trivial},
\[
m_\nu<L_{\lambda_2}<\frac{S^{N/2}}{2N},
\]
which is precisely the required strict bound.

\smallskip
\noindent\textbf{Case 2:} \(q<2^*\), \(\alpha+\beta=2^*\).
The compactness threshold is
\[
\frac{S^{N/2}}{N}
\left[
2^*\nu\,2^{\frac{2}{N-2}}
\left(\frac{\alpha}{2^*}\right)^{\alpha/2}
\left(\frac{\beta}{2^*}\right)^{\beta/2}
\right]^{-\frac{N-2}{2}}.
\]
It tends to infinity as \(\nu\to0^+\), so it exceeds
\(L_{\lambda_2}>m_\nu\) for all sufficiently small \(\nu>0\).

\smallskip
\noindent\textbf{Case 3:} \(q=\alpha+\beta=2^*\).
For the quantity \(M_{\alpha,\beta,\nu}\) defined in
Theorem~\ref{thm:compactness-ps}, we have
\[
1\le M_{\alpha,\beta,\nu}\le1+2^*\nu.
\]
Indeed, the expression defining the maximum equals one at the endpoints,
while \(s^{N/(N-2)}+(1-s)^{N/(N-2)}\le1\) and
\(s^{\alpha/2}(1-s)^{\beta/2}\le1\) on \([0,1]\).
Consequently, the compactness threshold satisfies
\[
\frac{S^{N/2}}{N}
\left[2^{\frac{2}{N-2}}M_{\alpha,\beta,\nu}\right]^{-\frac{N-2}{2}}
\ge\frac{S^{N/2}}{2N}(1+2^*\nu)^{-\frac{N-2}{2}}.
\]
By Theorem~\ref{existence semi-trivial},
\(L_{\lambda_2}<S^{N/2}/(2N)\). Hence the right-hand side exceeds
\(L_{\lambda_2}>m_\nu\) after decreasing \(\nu\).

Thus Theorem~\ref{thm:compactness-ps} applies in every case and yields,
up to a subsequence,
\[
(u_n,v_n)\to(u,v)\quad\text{strongly in }H.
\]
Since \(J_\nu'\) is continuous, \(J_\nu'(u,v)=0\).
By Lemma~\ref{asym:v-lower-bound}, \(v\not\equiv0\).
Continuity gives \(G_{\nu,1}(u,v)=G_{\nu,2}(u,v)=0\) and
\(J_\nu(u,v)=m_\nu<L_{\lambda_2}\). If \(u=0\), then
\(v\in N_{\lambda_2}\), contradicting
Proposition~\ref{least energy semi-trivial nehari}. Thus both components
are nonzero and \((u,v)\in\mathcal M_\nu\).
Finally, \eqref{two constraint level below les} and the definition of
\(\ell_\nu\) give \(m_\nu=\ell_\nu\).
{Since both \(J_\nu\) and \(\mathcal M_\nu\) are invariant under taking componentwise absolute values, \((|u|,|v|)\) is also a minimizer on \(\mathcal M_\nu\). Moreover, it is a free critical point of \(J_\nu\). Thus, \((|u|,|v|)\) is a nonnegative weak solution of \eqref{eq:general-neumann-system}. Since both components are nontrivial, the strong maximum principle yields \(|u|,|v|>0\) in \(\Omega\).}
\end{proof}

\begingroup

{The two attainment results, together with the classification of ground states, cover the full admissible range.}

\begin{proof}[Proof of Theorem~\ref{thm:intro-least-energy}]
The alternatives in Theorem~\ref{thm:intro-ground-classification}
cover all orderings of $\lambda_1,\lambda_2$ and all admissible
interaction exponents. Whenever part~(\ref{case:gs-nontrivial}) holds, every ground
state is fully nontrivial, so that $\ell_\nu=g_\nu$ is attained
for every $\nu>0$ by Theorem~\ref{thm:ground-state-attained}.

It therefore suffices to consider the regimes of part~(\ref{case:gs-semitrivial}).
If $\alpha,\beta\ge2$, Proposition~\ref{two constraint attainment}
gives, for sufficiently small $\nu$, a fully nontrivial solution
at level $m_\nu=\ell_\nu$.
If $\lambda_1<\lambda_2$, $1<\alpha<2\le\beta$,
Proposition~\ref{asym:attainment} gives the same conclusion.
The remaining asymmetric regime
$\lambda_2<\lambda_1$, $1<\beta<2\le\alpha$ follows from that
proposition after interchanging the two components and the
pairs $(\lambda_1,\alpha)$, $(\lambda_2,\beta)$.
These cases exhaust part~(\ref{case:gs-semitrivial}). The attained solutions may be chosen
positive by the corresponding attainment results and the ground-state
positivity assertion. Taking the minimum of the finitely many
thresholds needed in the relevant case completes the proof.
\end{proof}
\endgroup

\begingroup
We conclude by describing the limits of $g_\nu$ and $\ell_\nu$ as $\nu\to0^+$.

\begin{proof}[Proof of Proposition~\ref{prop:asymptotic-asymmetric-les}]
Let $\nu_n\to0^+$ and let $z_n=(u_n,v_n)\ne(0,0)$ be critical points of
$J_{\nu_n}$ with $J_{\nu_n}(z_n)\le L_{\lambda_2}$. By \eqref{coercivity},
$\{z_n\}$ is bounded in $H$, so that $J_0'(z_n)=O(\nu_n)$ in $H'$ and
$J_0(z_n)=J_{\nu_n}(z_n)+O(\nu_n)$. After passing to a subsequence, $J_{\nu_n}(z_n)$ converges to some $c\le L_{\lambda_2}$, so that $\{z_n\}$ is a Palais--Smale sequence for $J_0$ at level $c$. Since $L_{\lambda_2}<S^{N/2}/(2N)$ when
$q=2^*$, the compactness argument in Theorem~\ref{thm:compactness-ps}, applied to $J_0$ with only the pure-power nonlinearities, as in the proof of
Theorem~\ref{thm:intro-ground-classification}, gives, up to a subsequence,
\begin{equation}\label{eq:weak-coupling-limit}
z_n\to(u_0,v_0)\ \text{ strongly in }H,\qquad
J_{\nu_n}(z_n)\to\mathcal I_{\lambda_1}(u_0)+\mathcal I_{\lambda_2}(v_0),
\end{equation}
where $\mathcal I_{\lambda_1}'(u_0)=0$ and $\mathcal I_{\lambda_2}'(v_0)=0$.
Moreover, $(u_0,v_0)\ne(0,0)$, since the monotonicity of
the ground-state level gives
\[
J_{\nu_n}(z_n)\geq g_{\nu_n}\geq g_1>0
\]
for all sufficiently large $n$.

Let $z_n$ be ground states. Since each nonzero component in
\eqref{eq:weak-coupling-limit} contributes at least $L_{\lambda_1}$ to the
limit and $g_{\nu_n}\le L_{\lambda_1}$, we obtain
$g_{\nu_n}\to L_{\lambda_1}$. As $\{\nu_n\}$ is arbitrary,
$g_\nu\to L_{\lambda_1}$ as $\nu\to0^+$. Together with
Theorem~\ref{thm:intro-ground-classification}(\ref{case:gs-nontrivial}), this also proves (\ref{case:les-ground}).

\medskip
To prove (\ref{case:les-both-large}), let $(u_\nu,v_\nu)\in\mathcal M_\nu$ attain $m_\nu=\ell_\nu$;
see Proposition~\ref{two constraint attainment}. By
\eqref{two constraint strict upper bound} and \eqref{coercivity}, this family
is bounded in $H$.
Moreover, by \eqref{two constraint uniform bounds on ball},
both component norms are uniformly bounded away from zero.
Thus the scalar projection argument in the proof of
Lemma~\ref{asym:large-u} applies here as well. Together with
\eqref{two constraint strict upper bound}, it gives
\[
L_{\lambda_1}+L_{\lambda_2}-C\nu
\leq\ell_\nu<L_{\lambda_1}+L_{\lambda_2}.
\]

\medskip
We finally prove (\ref{case:les-asymmetric}). By Theorem~\ref{thm:intro-ground-classification}(\ref{case:gs-semitrivial})
and Proposition~\ref{asym:attainment}, for small $\nu$ we have
$g_\nu=L_{\lambda_1}$, every ground state is semi-trivial, and
$\ell_\nu=m_\nu<L_{\lambda_2}$ is attained. In particular, $g_\nu<\ell_\nu$.
Let $z_n=(u_{\nu_n},v_{\nu_n})$ be positive fully nontrivial least-energy
solutions. In \eqref{eq:weak-coupling-limit}, $v_0\not\equiv0$ by
Lemma~\ref{asym:v-lower-bound}. If $u_0\not\equiv0$, the limit energy would be
at least $L_{\lambda_1}+L_{\lambda_2}>L_{\lambda_2}$, a contradiction. Hence
$u_0=0$ and
\[
L_{\lambda_2}\le\mathcal I_{\lambda_2}(v_0)
=\lim_{n\to\infty}\ell_{\nu_n}\le L_{\lambda_2}.
\]
Thus, $v_0$ is a scalar least-energy solution, and it is positive by the
strong maximum principle. Setting $w_{\lambda_2}=v_0$, the strong convergence in \eqref{eq:weak-coupling-limit} is precisely the convergence claimed in part~(\ref{case:les-asymmetric}). As $\{\nu_n\}$ is arbitrary,
$\ell_\nu\to L_{\lambda_2}$ and $u_\nu\to0$ in $H^1(\Omega)$ as $\nu\to0^+$.
Finally, \eqref{two nehari first identity} and the bound on $v_\nu$ yield
\[
\|u_\nu\|_{\lambda_1}^2
\le C\|u_\nu\|_{\lambda_1}^q+C\nu\|u_\nu\|_{\lambda_1}^\alpha.
\]
Absorbing the first term and dividing by $\|u_\nu\|_{\lambda_1}^\alpha>0$, we
obtain $\|u_\nu\|_{\lambda_1}=O\bigl(\nu^{\frac1{2-\alpha}}\bigr)$.
\end{proof}

\endgroup

\begin{remark}
The case $\lambda_1>\lambda_2$ follows by interchanging the two components
together with the exponents $\alpha$ and $\beta$.
\end{remark}

\end{document}